\documentclass[12pt,reqno]{amsart}

\usepackage[T1]{fontenc}
\usepackage[utf8]{inputenc}
\usepackage[english]{babel}
\usepackage{amsmath,amssymb,amsthm,mathtools}
\usepackage{dsfont}
\usepackage{microtype}
\usepackage{indentfirst}
\usepackage[left=2.7cm,right=2.7cm,top=2.8cm,bottom=2.8cm]{geometry}

\usepackage[
  colorlinks=true,
  linkcolor=blue,
  citecolor=blue,
  urlcolor=blue
]{hyperref}
\usepackage{mathrsfs}

\numberwithin{equation}{section}

\newtheorem{theorem}{Theorem}[section]
\newtheorem{proposition}[theorem]{Proposition}
\newtheorem{lemma}[theorem]{Lemma}
\newtheorem{corollary}[theorem]{Corollary}

\theoremstyle{definition}
\newtheorem{definition}[theorem]{Definition}

\theoremstyle{remark}
\newtheorem{remark}[theorem]{Remark}

\newcommand{\dd}{\,\mathrm{d}}

\newcommand{\diver}{\operatorname{div}}
\newcommand{\R}{\mathds R}

\newcommand{\M}{\mathcal M}

\newcommand{\dist}{\operatorname{dist}}
\newcommand{\supp}{\operatorname{supp}}

\newcommand{\norm}[1]{\lVert#1\rVert}
\newcommand{\ip}[2]{\langle#1,#2\rangle}
\newcommand{\Span}{\operatorname{span}}
\newcommand{\Damb}{\mathcal D_{\rm amb}}
\newcommand{\Dint}{\mathcal D_{\rm int}}
\newcommand{\sphere}{\mathds S_+^{n}}
\newcommand{\Es}{\mathcal E}

\begin{document}	

\title[Quantitative stability for Sobolev Inequalities]{Quantitative Stability for Sobolev Inequalities with Monomial Weights}
	
\author[J. M. do \'{O}]{Jo\~{a}o Marcos do \'{O}}
\address{Universidade Federal da Para\'iba, Departamento de Matem\'atica
\newline\indent
58051-900 Jo\~{a}o Pessoa, PB, Brazil}
\email{\href{mailto:jmbo@mat.ufpb.br}{jmbo@mat.ufpb.br}}

\author[L. M. P. Silva]{Lucas M. P. Silva}
\address{Universidade Federal da Para\'iba, Departamento de Matem\'atica
\newline\indent
58051-900 Jo\~{a}o Pessoa, PB, Brazil}
\email{\href{mailto:lmpes@mat.ufpb.br}{lmpes@mat.ufpb.br}}



		
\begin{abstract}
We establish quantitative stability for the sharp critical weighted Sobolev inequality on $\R^N\times(0,\infty)^M$ with monomial weights $w(x,t)=\prod_{j=1}^{M}t_j^{a_j}$, where $a_j\geq 0$, in the quadratic case, with effective dimension $d=N+M+\sum_{j=1}^{M}a_j>2$. We determine the complete spectrum of the weighted linearized operator at an extremal, including its eigenspaces and multiplicities. The first eigenvalue beyond the symmetry modes yields the optimal transverse quadratic coefficient $4/(d+4)$, which leads to a nonlinear local stability estimate with every strictly smaller positive coefficient. We also establish compactness of extremizing sequences modulo admissible dilations and translations in the unrestricted variables. Combined with local stability, this yields a global quadratic stability inequality with a positive constant. We show that the stability estimate with coefficient $4/(d+4)$ fails in every relative neighborhood of the extremal manifold. Consequently, the optimal global stability constant is strictly smaller than $4/(d+4)$.
\end{abstract}

\maketitle

\section{Introduction}\label{sec:intro}


Throughout this paper, let $N$ and $M$ be positive integers
and let $a_1,\ldots,a_M$ be nonnegative real numbers. Set
\[
\Sigma := \R^N \times (0,\infty)^M,
\qquad
w(x,t) := \prod_{j=1}^M t_j^{a_j},
\qquad
\dd\mu := w(x,t)\dd x\dd t.
\]
Let
\[
n := N+M,
\qquad
d := n+\sum_{j=1}^M a_j
\]
denote the ambient Euclidean dimension and the effective
dimension, respectively. Assume that $d>2$ and define
\[
2^* := \frac{2d}{d-2},
\qquad
\alpha := \frac{d-2}{2}.
\]
For $1\leq s\leq\infty$, write
\[
L^s(\mu) := L^s(\Sigma,\mu),\qquad \norm{\cdot}_{s}:=\norm{\cdot}_{L^s(\mu)}.
\]


Define
\[
 H:=\left\{u\in L^1_{\mathrm{loc}}(\Sigma):\nabla u\in L^2(\mu;\R^{n}),\ 
        \mu(\{|u|>b\})<\infty\text{ for every }b>0\right\},
\]
where derivatives are understood in the distributional sense on $\Sigma$ and functions are identified almost everywhere.
We equip $H$ with
\[
\ip{u}{h}_H:=\int_\Sigma\nabla u\cdot\nabla h\dd\mu,\qquad \norm{u}_H^2:=\ip{u}{u}_H.
\]

In this paper, we prove a stability result for the following
sharp weighted Sobolev inequality established by Nguyen~\cite[Proposition~4.1]{Nguyen2015} for $p=2$:
\begin{equation}\label{eq:w-sobolev}
  \left (\int_{\Sigma} |u(x,t)|^{2^*}\,w(x,t)  \dd x \dd t\right )^{1/2^*} \leq S\left (\int_{\Sigma} |\nabla u(x,t)|^{2}\,w(x,t) \dd x \dd t\right )^{1/2}   
\end{equation}
for every $u \in H$.
Given $R>0$, set
\[
B_R:=\{(x,t)\in\R^{n}: |(x,t)|<R\},
\qquad
\Sigma_R:=\Sigma\cap B_R.
\]
The sharp constant $S$ in~\eqref{eq:w-sobolev} is given by
\begin{equation}\label{eq:normalization-ledger}
S=\left(\frac{1}{d(d-2)}\right)^{\frac12}
\left[
\frac{\Gamma(d/2)\Gamma(d/2+1)}{\Gamma(d)}I_w
\right]^{-\frac1d}, \qquad I_w:=\int_{\Sigma_1}w(x,t)\dd x\dd t
=\mu(\Sigma_1).
\end{equation}

The function space $H$ is defined as in~\cite{Nguyen2015}. No zero-trace condition is imposed. Proposition~\ref{prop:complete-new} identifies $H$ with the finite-energy subspace of
$L^{2^*}(\mu)$, while Lemma~\ref{lem:density} shows that $H$ is the energy closure of
restrictions of smooth, compactly supported functions on $\R^{n}$. 
The normalized bubble and its dilated and translated copies are given by
\begin{equation}\label{eq:extrema-func}
 v(x,t)=(k+|x|^2+|t|^2)^{-\alpha},\qquad
 v_{\lambda,y}(x,t)=\lambda^\alpha v(\lambda(x-y),\lambda t),
\end{equation}
for $\lambda>0$ and $y \in \R^N$.
The constant $k>0$ is chosen such that
\[
\norm v^{2^*}_{2^*}=\int_{\Sigma} |v|^{2^*}\dd \mu =1.
\]
Define the extremal family
\begin{equation}\label{eq:def-M}
    \M:= \{ cv_{\lambda,y} \colon c \in \R,\ \lambda>0,\ y \in \R^{N}\}.
\end{equation}
Proposition~\ref{prop:dist-attainment} shows that $\M \setminus \{\mathrm{0}\}$  is a smooth $(N+2)$-dimensional submanifold of $H$. 
For $u\in H$, define the Sobolev deficit and the distance
 to the extremal family by
\[
\delta(u):=\norm u_H^2-S^{-2}\norm u_{2^*}^2,
\qquad
\dist_H(u,\mathcal M)
:=\inf_{U\in\mathcal M}\norm{u-U}_H.
\]

\subsection{Main results}

\begin{theorem}[Complete spectral decomposition]
\label{thm:spectral-decomp}
Let $v$ be the normalized positive bubble defined in~\eqref{eq:extrema-func} and let $\mathcal L_v$ be the operator introduced in Definition~\ref{def:operator}. The distinct eigenvalues of $\mathcal L_v$ are
\begin{equation}\label{eq:distinct-eigenvalues}
    \Gamma_\ell
    = k(2\ell+d-2)(2\ell+d),
    \qquad \ell=0,1,2,\ldots.
\end{equation}
The eigenspace associated with $\Gamma_\ell$ is
\begin{equation}\label{eq:spectral-eigenspaces}
    \ker(\mathcal L_v-\Gamma_\ell I)
    =
    \left\{
        v(p\circ\Phi):p\in\mathcal Y_\ell
    \right\}.
\end{equation}
The multiplicities
$m_\ell:=\dim\mathcal Y_\ell$
are determined by the generating function
\begin{equation}\label{eq:multiplicity-generating-function}
    \sum_{\ell=0}^{\infty}m_\ell z^\ell
    =
    \frac{1}{(1-z)^{N+1}(1-z^2)^{M-1}},
    \qquad |z|<1.
\end{equation}
In particular,
\begin{equation}\label{eq:first-three-multiplicities}
    m_0=1,
    \qquad
    m_1=N+1,
    \qquad
    m_2=\binom{N+2}{2}+M-1.
\end{equation}
Thus, the multiplicities depend only on $N$ and $M$ and are independent of the values of the nonnegative weight exponents $a_1,\ldots,a_M$.
Listing the eigenvalues in nondecreasing order,
counting multiplicities, we obtain
\begin{equation}\label{eq:first-eigenvalue}
    \gamma_1=S^{-2},
    \qquad
    E_1=\Span\{v\},
\end{equation}
\begin{equation}\label{eq:second-eigenvalue}
    \begin{aligned}
        \gamma_2=\cdots=\gamma_{N+2}
        &=(2^*-1)S^{-2},\\
        E_2
        &=\Span\left\{
            \left.\partial_\lambda v_{\lambda,0}
            \right|_{\lambda=1},
            \left.\partial_{y_i}v_{1,y}
            \right|_{y=0}
            :1\leq i\leq N
        \right\},
    \end{aligned}
\end{equation}
and
\begin{equation}\label{eq:third-eigenvalue}
    \gamma_{N+3}
    =\cdots=
    \gamma_{N+2+m_2}
    =k(d+2)(d+4).
\end{equation}
The eigenvalues and their multiplicities are the same
for every normalized positive bubble $v_{\lambda,y}$.
\end{theorem}

The sequence $(\Gamma_\ell)_{\ell\geq 0}$ lists the distinct eigenvalues according to polynomial degree, whereas $(\gamma_j)_{j\geq 1}$ repeats each eigenvalue $\Gamma_\ell$ according to its multiplicity $m_\ell$.

Formula~\eqref{eq:first-three-multiplicities} shows that, for fixed $N$, the first difference in spectral multiplicities between the single-weight case $M=1$ and the product-weight case $M\geq 2$ occurs at degree two, where the multiplicity increases by $M-1$. This is precisely the degree associated with the first eigenvalue beyond the symmetry modes. More explicitly, when $M\geq 2$, the additional quadratic modes can be represented by the restrictions
to $\sphere$ of the homogeneous polynomials
\begin{equation}\label{eq:additional-quadratic-modes}
    P_j(\xi,\zeta,\eta)
    =
    \frac{\eta_j^2}{a_j+1}
    -
    \frac{\eta_M^2}{a_M+1},
    \qquad j=1,\ldots,M-1.
\end{equation}
Indeed, for the weighted differential operator
$\mathscr D$ introduced in Section~\ref{sec:complete-spec}, we have
\[
    \mathscr D(\eta_j^2)=2(a_j+1),
\]
and hence $\mathscr DP_j=0$. These polynomials are linearly independent and even in each constrained variable. Their restrictions therefore belong to $\mathcal Y_2$.
Although these additional modes increase the dimension of the first transverse eigenspace, the sharp transverse quadratic coefficient
\[
    1-\frac{\Gamma_1}{\Gamma_2}
    =\frac{4}{d+4}
\]
depends only on the effective dimension $d$. Remark~\ref{rem:spectral-multiplicities} establishes the multiplicity formula, and Corollary~\ref{cor:gap-new} gives the sharp transverse estimate.

\begin{theorem}[Local stability]\label{thm:local-stability}
Let $0<b<4/(d+4)$. There exists $\varepsilon_b\in(0,1)$, depending only on $N,M,a_1,\ldots,a_M,b$, such that
\[
\delta(u)\ge b\,\dist_H(u,\mathcal M)^2
\]
for every $u\in H$ satisfying
$\dist_H(u,\mathcal M)\le\varepsilon_b\norm u_H$.
\end{theorem}

The coefficient $4/(d+4)$ is sharp for the quadratic expansion of the deficit in directions orthogonal to $T_v\mathcal M$. Theorem~\ref{thm:strict-stability-constant} shows that the nonlinear estimate fails at this endpoint, even in arbitrarily small relative neighborhoods of $\mathcal M$.

\begin{theorem}[Compactness of extremizing sequences]\label{thm:compact-main}
Let $(u_j)$ be a sequence in $H$ with $\norm{u_j}_H=1$ and $\norm{u_j}_{2^*}\longrightarrow S$. Then there exist a subsequence, still denoted by $(u_j)$, sequences $(\rho_j)\subset(0,\infty)$, $(z_j)\subset\R^N$, and a function $U\in\M$ with $\norm{U}_H=1$ such that
\[
 \rho_j^\alpha u_j(\rho_j(\cdot-z_j),\rho_j\,\cdot)\to U
 \quad\text{strongly in } H.
\]
\end{theorem}

\begin{theorem}[Global stability]\label{thm:global-stability}
There exists a constant $\beta>0$, depending only on $N,M,a_1,\ldots,a_M$, such that
\[
\delta(u)\ge\beta\,\dist_H(u,\mathcal M)^2
\]
for every $u \in H$.
\end{theorem}

To compare the optimal global stability constant with the sharp transverse quadratic coefficient, set
\begin{equation}\label{eq:optimal-stability-constant}
\beta_{\mathrm{opt}}:=\inf_{u\in H\setminus\mathcal M}\frac{\delta(u)}{\dist_H(u,\mathcal M)^2}.
\end{equation}
Theorem~\ref{thm:global-stability} gives $\beta_{\mathrm{opt}}>0$. The strict upper bound below follows from perturbations of a single normalized bubble.

\begin{theorem}[Strict inequality for the optimal
stability constant]\label{thm:strict-stability-constant}

Under the assumptions of Theorem~\ref{thm:global-stability}, 
\begin{equation}\label{eq:strict-stability-constant}
0<\beta_{\mathrm{opt}}<\frac{4}{d+4}.
\end{equation}
Moreover, for every $\varepsilon>0$ there exists $u\in H\setminus\mathcal M$ such that $\dist_H(u,\mathcal M)<\varepsilon\norm u_H$ and
\[
\delta(u)<\frac{4}{d+4}\dist_H(u,\mathcal M)^2.
\]
\end{theorem}
The proof in Section~\ref{subsec:strict-stability-constant} adapts the perturbation argument of K\"onig~\cite{Konig2023} to the weighted spherical orthant.

\subsection{Related work}\label{sec:related-results}

Quantitative stability of sharp Sobolev inequalities originates in the work of Bianchi and Egnell~\cite{BianchiEgnell1991}. For the classical Sobolev inequality on $\R^n$, $n\geq 3$, they proved that its deficit controls the square of the homogeneous Sobolev distance to the manifold of Aubin--Talenti extremals. Their proof combines the linearized analysis near the extremal manifold with a concentration--compactness argument.

Later, Figalli and Zhang~\cite{FigalliZhang2022}
established sharp quantitative stability estimates for the $p$-Sobolev inequality on $\R^n$ for every $p \in (1,n)$. Their estimate controls the normalized gradient distance to the extremal manifold with the optimal exponent $\max\{2,p\}$.

Cabr\'e and Ros-Oton~\cite{CabreRosOton2013} established
sharp Sobolev inequalities for monomial weights with
nonnegative real exponents. Their proof combines an
ABP argument for the weighted isoperimetric inequality
with weighted rearrangement. The critical exponent is
determined by the effective dimension, which includes
the homogeneity of the weight. For integer exponents,
the weighted inequalities admit a Euclidean interpretation
through radial symmetry in blocks of variables.

Nguyen~\cite{Nguyen2015} subsequently gave a mass
transportation proof of these sharp Sobolev inequalities,
adapting the method of Cordero-Erausquin, Nazaret, and Villani~\cite{Cordero}. His approach also yields weighted Gagliardo--Nirenberg inequalities and a complete characterization of the Sobolev extremals for products of monomial weights on orthants. In particular, Proposition~4.1 of that work provides the sharp constant and the equality cases for the Sobolev inequality considered here.

For quantitative stability, Seuffert~\cite{Seuffert2017,SeuffertCorrigendum2021} extended the Bianchi--Egnell estimate to the continuous-dimensional Sobolev inequality of Bakry, Gentil, and Ledoux. His setting is $\R^n\times(0,\infty)$ with measure $\rho^{m-1}\dd\rho\dd x$, up to a constant normalization, in the range $m\geq1$, $n\geq1$, and $m+n>2$, as specified in the 2021 corrigendum. Taking $m=a_1+1$ and $n=N$ recovers the case $M=1$ of our problem. The proof combines local spectral analysis with concentration--compactness in continuous dimensions. For $M\geq2$, the product weight introduces angular dependence that is absent from Seuffert's setting. This distinction is already visible when $M=2$.
Writing
\[
t_1=r\cos\theta,\qquad t_2=r\sin\theta,
\qquad r>0,\quad 0<\theta<\frac{\pi}{2},
\]
and expressing $u$ in these coordinates, we obtain
\[
\int_\Sigma |\nabla u|^2\dd\mu
=
\int_{\R^N}\int_0^\infty\int_0^{\pi/2}
\left(
|\nabla_xu|^2+|\partial_ru|^2
+\frac{|\partial_\theta u|^2}{r^2}
\right)
r^{a_1+a_2+1}
(\cos\theta)^{a_1}(\sin\theta)^{a_2}
\dd\theta\dd r\dd x.
\]
Restricting the problem to functions independent of $\theta$ eliminates the angular part of the energy. To account for this angular dependence, we work on the spherical orthant and use weighted spherical harmonics satisfying the natural zero-flux boundary condition encoded in the variational formulation of Lemma~\ref{lem:polynomial-new}.

For $M=1$, a concentration point on the spherical orthant lies either in the interior or on its single boundary face. For $M\ge2$, concentration may also occur on intermediate boundary strata, where some constrained coordinates vanish and others remain positive. Such points cannot be moved to the common face by the admissible translations, which act only in the unrestricted variables. Lemma~\ref{lem:strata-new} rules out concentration at every point with at least one positive constrained coordinate $\eta_j$. After localizing near such a point on the spherical orthant, we pull back the localized functions to $\Sigma$. Their supports are bounded away from $t_j=0$, so we may extend them by zero across this face and apply the Sobolev inequality on the enlarged domain. If $a_j>0$, removing the weight factor $t_j^{a_j}$ lowers the effective dimension and improves local integrability. If $a_j=0$, enlarging the domain strictly decreases the sharp Sobolev constant. This leaves only the common face $\eta_1=\cdots=\eta_M=0$, where the centering identities exclude concentration.

When all weight exponents are nonnegative integers, the problem can be lifted to a higher-dimensional Euclidean Sobolev problem by introducing radial blocks. For fixed $d$ there are only finitely many integer parameter tuples, so Theorem~\ref{thm:global-stability} already gives a uniform positive constant in this case. Corollary~\ref{cor:integer-weight-comparison} compares it directly with the Euclidean estimate: one ninth of any admissible Bianchi--Egnell constant in dimension $d$ suffices. 

\bigskip 

Ciraolo, Pacella, and Polvara~\cite{CiraoloPacellaPolvara2025}
proved a stability estimate for unweighted cones under a nondegeneracy assumption on the Sobolev minimizers. Their theorem allows minimizers that are not radial, so the structure of the extremal family need not be known explicitly. In our setting, the extremals are classified, and the spectral calculation verifies nondegeneracy modulo the admissible symmetries for every choice of the weight exponents. 

Dou and Liu~\cite{DouLiu2026} also studied weighted Sobolev stability on the half-space for divergence-form operators with boundary degeneracy, including stability of critical points. The latter concerns approximate solutions of the Euler--Lagrange equation, whereas our estimate controls the distance to the extremal family through the Sobolev deficit.

The isoperimetric origin of the sharp weighted Sobolev inequality also connects our problem with Cinti, Glaudo, Pratelli, Ros-Oton, and Serra~\cite{CintiGlaudoPratelliRosOtonSerra2022}. For homogeneous weights satisfying a concavity condition, they control the weighted symmetric-difference distance from a set to an isoperimetric minimizer by its perimeter deficit. Nonconstant monomial weights satisfy their weight assumptions. Transferring such geometric stability to the present estimate would additionally require control of the weighted gradient distance between functions.

Gurka, Lang, and Mihula~\cite{GurkaLangMihula2025} studied Sobolev--Lorentz embeddings with homogeneous weights in convex cones and computed their measures of noncompactness and Bernstein numbers. Our compactness result concerns sequences extremizing the critical Sobolev inequality: after admissible translations and dilations, a subsequence converges strongly in $H$ to an extremal. This property is compatible with noncompactness of the embedding and provides the compactness step in the proof of global stability.

In the classical Sobolev setting, K\"onig~\cite{Konig2023} proved that the optimal Bianchi--Egnell constant is strictly smaller than the coefficient given by the local spectral analysis. He subsequently proved that the stability quotient admits a minimizer~\cite{Konig2025}.
Theorem~\ref{thm:strict-stability-constant} extends the strict inequality to monomial weights with arbitrary nonnegative real exponents. We use a degree-two weighted spherical harmonic with positive third moment. In the general weighted setting, we do not determine the exact value of $\beta_{\mathrm{opt}}$ or whether the infimum in~\eqref{eq:optimal-stability-constant} is attained.

One relevant question concerns the dependence of stability estimates on dimension. Dolbeault,
Esteban, Figalli, Frank, and Loss~\cite{DolbeaultEstebanFigalliFrankLoss2025} established quantitative stability estimates for the classical Sobolev inequality with explicit constants and optimal dimensional dependence. Their results yield a quantitative stability estimate for the Gaussian log-Sobolev inequality with a dimension-free constant. In our weighted setting, the effective dimension $d$ need not be an integer, and our global stability theorem does not provide an explicit constant or quantify its dependence on the weight exponents. 

Lam, Lu, and Russanov~\cite{LamLuRussanov2026} studied sharp Poincar\'e and Brascamp--Lieb stability inequalities with full monomial Gaussian weights. Although their inequalities and underlying measures differ from ours, their results illustrate the importance of spectral analysis in problems involving multiple monomial weights.

\section{Functional framework and linearization}\label{sec:preliminaries}
\subsection{The weighted energy space}\label{sec:energy-space}
\begin{definition}\label{def:complete}
Set $\Damb=\{\psi|_\Sigma:\psi\in C_c^\infty(\R^{n})\}$ and $\Dint=C_c^\infty(\Sigma)$. Members of $\Damb$ may have nonzero boundary values.
\end{definition}

\begin{proposition}\label{prop:complete-new}
The space $H$, equipped with the inner product
\[
    \langle u,v\rangle_H
    := \int_{\Sigma} \nabla u \cdot \nabla v \dd \mu,
\]
is a Hilbert space. Moreover, identifying functions that agree
$\mu$-almost everywhere, we have
\begin{equation}\label{eq:def-H-2}
  H =\left\{ u \in L^{2^*}(\Sigma,\mu) \colon \nabla u \in L^2(\Sigma,\mu;\R^n)\right\},   
\end{equation}
where $\nabla u$ is understood in the distributional sense. In particular, if $u,v \in H$ satisfy
$\nabla u = \nabla v$ $\mu$-almost everywhere in $\Sigma$,
then $u=v$ $\mu$-almost everywhere in $\Sigma$.

\end{proposition}

The proof is given in Appendix~\ref{app:completeness}.

\begin{lemma}\label{lem:density}
For every $u\in H$, there exists a sequence $(u_j)_{j\in\mathds N}\subset\Damb$ such that
\[
 \norm{u_j-u}_H+\norm{u_j-u}_{2^*}\longrightarrow0.
\]
\end{lemma}

The proof is given in Appendix~\ref{app:density}.

\begin{remark}
Lemma~\ref{lem:density} establishes the density of restrictions of
ambient smooth functions in the energy space $H$.
This does not imply that $H$ coincides with the
energy closure of $C_c^\infty(\Sigma)$.

Related density and trace properties of Sobolev
spaces with monomial weights were investigated
by Castro and Cornejo~\cite{CastroCornejo2023}.
In particular, their results distinguish between
the regimes $a_j<p-1$ and $a_j\geq p-1$,
which, for $p=2$, correspond to $a_j<1$
and $a_j\geq 1$, respectively.

Since the present paper considers a homogeneous
energy space and requires simultaneous approximation
in the energy and critical Lebesgue norms,
the density statement in Lemma~\ref{lem:density} is proved directly.
\end{remark}

\subsection{Extremals and symmetries}\label{sec:normalization-new}

\begin{proposition}\label{prop:bubble-new}
Let $v$ be the extremal function defined in equation~\eqref{eq:extrema-func}. The integral $I_w$ defined in~\eqref{eq:normalization-ledger} satisfies
\[
 I_w=\frac{\pi^{N/2}\prod_{j=1}^{M}\Gamma((a_j+1)/2)}{2^M\Gamma(d/2+1)}.
\]
The choice
\[
k=\left (\frac{dI_w}{2}\frac{\Gamma(d/2)^2}{\Gamma(d)}\right )^{\frac 2d}
\]
normalizes $v$ in $L^{2^*}(\mu)$ and gives
\[
\norm v_H^2=S^{-2}=d(d-2)k.
\]
Moreover, the following weak identity holds:
\begin{equation}\label{eq:euler-lagrange-1}
 \ip{v}{h}_H=S^{-2}\int_\Sigma v^{2^*-1}h\dd\mu\qquad \text{for every } h \in H. 
\end{equation}
\end{proposition}
\begin{proof}
The change of variables $(x,t)=R(\xi,\tau)$ gives
\[
\mu(\Sigma\cap B_R)
=
R^{N+M+\sum_{j=1}^M a_j}
\int_{\Sigma\cap B_1}
\prod_{j=1}^M \tau_j^{a_j}\dd \xi \dd \tau=I_wR^d.
\]
The pushforward of $\mu$ under the radial
map $(x,t)\mapsto |(x,t)|$ has density
$dI_wr^{d-1}$ on $(0,\infty)$. Indeed, for
$0\leq a<b<\infty$,
\[
\mu\bigl(\{(x,t)\in\Sigma:a<|(x,t)|\leq b\}\bigr)
=
I_w(b^d-a^d)
=
dI_w\int_a^b r^{d-1}\dd r.
\]
Thus, for every nonnegative Borel function
$F:[0,\infty)\to[0,\infty]$,
\[
\int_\Sigma F(|(x,t)|)\dd \mu
=
dI_w\int_0^\infty F(r)r^{d-1}\dd r.
\]
To compute $I_w$, we evaluate the Gaussian integral
\[
J:=\int_\Sigma e^{-(|x|^2+|t|^2)}\dd \mu
\]
in two different ways. By Tonelli's theorem,
\[
J
=
\left(\int_{\R}e^{-s^2}\dd s\right)^N
\prod_{j=1}^M
\left(\int_0^\infty e^{-s^2}s^{a_j}\dd s\right).
\]
Using the substitution $z=s^2$, we obtain
\[
\int_0^\infty e^{-s^2}s^{a_j}\dd s
=
\frac12\int_0^\infty e^{-z}z^{(a_j-1)/2}\dd z
=
\frac12\Gamma\!\left(\frac{a_j+1}{2}\right).
\]
Since $\int_{\R}e^{-s^2}\dd s=\sqrt{\pi}$,
it follows that
\[
J
=
\frac{\pi^{N/2}}{2^M}
\prod_{j=1}^M
\Gamma\!\left(\frac{a_j+1}{2}\right).
\]
On the other hand, the radial integration formula gives
\[
J
=
dI_w\int_0^\infty e^{-r^2}r^{d-1}\dd r
=
\frac{dI_w}{2}\Gamma\!\left(\frac d2\right)
=
I_w\Gamma\!\left(\frac d2+1\right).
\]
Comparing these expressions yields
\[
 I_w=\frac{\pi^{N/2}\prod_{j=1}^{M}\Gamma((a_j+1)/2)}{2^M\Gamma(d/2+1)}.
\]
For $k>0$ and $s>d/2$, the radial integration formula gives
\[
\int_\Sigma (k+r^2)^{-s}\dd \mu
=
dI_w\int_0^\infty (k+r^2)^{-s}r^{d-1}\dd r.
\]
This integral is finite: near the origin the radial integrand
is asymptotic to $k^{-s}r^{d-1}$, whereas at infinity it is
asymptotic to $r^{d-1-2s}$, which is integrable precisely
when $s>d/2$.
Making the substitutions $r=\sqrt{k}\,z$ and then $y=z^2$,
we obtain
\[
\begin{aligned}
\int_\Sigma (k+r^2)^{-s}\dd \mu
&=
dI_w k^{d/2-s}
\int_0^\infty (1+z^2)^{-s}z^{d-1}\dd z\\
&=
\frac{dI_w}{2}k^{d/2-s}
\int_0^\infty \frac{y^{d/2-1}}{(1+y)^s}\dd y\\
&=
\frac{dI_w}{2}k^{d/2-s}
\frac{\Gamma(d/2)\Gamma(s-d/2)}{\Gamma(s)}.
\end{aligned}
\]
In the last equality, we used the beta integral
\[
\int_0^\infty
\frac{y^{A-1}}{(1+y)^{A+B}}\dd y
=
\frac{\Gamma(A)\Gamma(B)}{\Gamma(A+B)},
\qquad A,B>0,
\]
with $A=d/2$ and $B=s-d/2$.
Weighted radial integration applied to
\[
v(r)=(k+r^2)^{-\alpha},
\qquad
\alpha=\frac{d-2}{2},
\qquad
2^*=\frac{2d}{d-2}
\]
gives
\[
\int_\Sigma v^{2^*}\dd\mu=C_w k^{-d/2},
\qquad
C_w:=\frac{dI_w}{2}
\frac{\Gamma(d/2)^2}{\Gamma(d)}.
\]
Thus, $k=C_w^{2/d}$ normalizes $v$ in $L^{2^*}(\mu)$.

Combining~\eqref{eq:normalization-ledger} with the identity $\Gamma(d/2+1)=(d/2)\Gamma(d/2)$ yields
\[
S^{-2}
=d(d-2)
\left[
\frac{\Gamma(d/2)\Gamma(d/2+1)}{\Gamma(d)}I_w
\right]^{\frac 2d}=d(d-2)k.
\]
In the interior of $\Sigma$, we define the weighted Laplacian
\[
\Delta_w=w^{-1}\diver(w\nabla).
\]
Fix $h=\psi|_{\Sigma}$, $\psi \in C^{\infty}_{c}(\R^n)$, and choose $R>0$ with $\supp \psi \subset B_R$. Set
\[
\Sigma_{R,\varepsilon}:=B_R\cap\{(x,t)\in\Sigma\colon t_j>\varepsilon, j=1,\dots,M\}.
\]
Integration by parts gives
\[
\begin{aligned}
\int_{\Sigma_{R,\varepsilon}} \Delta_w v\,h\dd \mu &= \int_{\Sigma_{R,\varepsilon}} \diver (w \nabla v)\,h\dd x \dd t\\  
&=-\int_{\Sigma_{R,\varepsilon}} \nabla v \cdot \nabla h\,w \dd x \dd t + \int_{\partial\Sigma_{R,\varepsilon}} h \partial_{\nu} v\,w \dd \mathcal H^{n-1}
\\  
&=- \int_{\Sigma_{R,\varepsilon}} \nabla v \cdot \nabla h\dd \mu + \int_{\partial\Sigma_{R,\varepsilon}} h \partial_{\nu} v\,w \dd \mathcal H^{n-1}. 
\end{aligned}
\]
On the spherical boundary of $\Sigma_{R,\varepsilon}$, $h$ vanishes. On the truncated faces
\[
\Gamma_{j,\varepsilon}
:=B_R\cap\{t_j=\varepsilon,\ t_i>\varepsilon
\text{ for }i\ne j\},
\]
the outward normal is $\nu=-e_{t_j}$, so
\[
w\,\partial_\nu v
=(d-2)\varepsilon^{a_j+1}
(k+|x|^2+|t|^2)^{-d/2}
\prod_{i\ne j}t_i^{a_i}.
\]
Since $h$ is bounded and $k>0$, we have
\[
\left|
\int_{\Gamma_{j,\varepsilon}}
h w\,\partial_\nu v\dd \mathcal H^{n-1}
\right|
\le
C\varepsilon^{a_j+1}
\prod_{i\ne j}\int_0^R s^{a_i}\dd s
\le C'\varepsilon^{a_j+1}
\longrightarrow0
\]
as $\varepsilon \to 0^+$. We then obtain 
\[
\int_{\Sigma} \Delta_w v\,h\dd \mu=\int_{\Sigma_R} \Delta_w v\,h\dd \mu = - \int_{\Sigma_R} \nabla v \cdot \nabla h\dd \mu = -\int_{\Sigma} \nabla v \cdot \nabla h\dd \mu,
\]
for every $h \in \Damb$.
Differentiation of $v=v(r)$ gives
\begin{align*}
-\Delta_w v
&=d(d-2)(k+r^2)^{-d/2}
  -d(d-2)r^2(k+r^2)^{-(d+2)/2}\\
&=d(d-2)k(k+r^2)^{-(d+2)/2}=S^{-2}v^{2^*-1}.
\end{align*}
Therefore,
\begin{equation}\label{eq:weak_smooth}
   \int_{\Sigma} \nabla v \cdot \nabla h\dd \mu = S^{-2}\int_{\Sigma}  v^{2^*-1} h  \dd \mu,\qquad h \in \Damb. 
\end{equation}
Let $h\in H$ and choose an approximating sequence
$(h_m)\subset\Damb$. By Cauchy--Schwarz,
\[
\left|
\int_\Sigma\nabla v\cdot\nabla(h_m-h)\dd \mu
\right|
\le
\norm v_H\norm{h_m-h}_H
\longrightarrow0.
\]
H\"older's inequality, the normalization
$\norm v_{2^*}=1$, and the Sobolev inequality imply
\[
\begin{aligned}
S^{-2}\left|
\int_\Sigma v^{2^*-1}(h_m-h)\dd \mu
\right|
&\le
S^{-2}\norm v_{L^{2^*}(\mu)}^{2^*-1}
\norm{h_m-h}_{L^{2^*}(\mu)}\\
&\le S^{-1}\norm{h_m-h}_H
\longrightarrow0.
\end{aligned}
\]
Therefore~\eqref{eq:weak_smooth} holds for $h\in H$. 
\end{proof}

\begin{lemma}\label{lem:symmetry-new}
Let $(\lambda,y)\in(0,\infty)\times\R^N$. The map $T_{\lambda,y}:H\to H$,
\[
(T_{\lambda,y}u)(x,t)
:=\lambda^\alpha u\bigl(\lambda(x-y),\lambda t\bigr)
\]
is a linear bijection and satisfies
\[
\langle T_{\lambda,y}u,T_{\lambda,y}h\rangle_H
=\ip{u}{h}_H
\]
for every $u,h\in H$. The inverse map is
\[
T_{\lambda,y}^{-1}=T_{\frac{1}{\lambda},-\lambda y},
\]
and $T_{\lambda,y}\mathcal M=\mathcal M$. For every $u\in H$,
\[
\delta(T_{\lambda,y}u)=\delta(u),
\qquad
\dist_H(T_{\lambda,y}u,\mathcal M)
=\dist_H(u,\mathcal M), \qquad \norm {T_{\lambda,y}u}_{L^{2^*}(\mu)}=\norm u_{L^{2^*}(\mu)}.
\]
The weak equation~\eqref{eq:euler-lagrange-1} remains valid with $v$ replaced by $T_{\lambda,y}v$.
\end{lemma}
\begin{remark}
   The same formula for $T_{\lambda,y}$ defines a linear isometric bijection of $L^{2^*}(\mu)$ onto itself, with the same inverse. 
\end{remark}

\begin{proof}[Proof of Lemma~\ref{lem:symmetry-new}]
The change of variables $(x',t') =(\lambda(x-y),\lambda t)$ and chain rule for weak derivatives give
\[
\nabla(T_{\lambda,y}u)(x,t)
=
\lambda^{\alpha+1}
\nabla u(\lambda(x-y),\lambda t).
\]
For $u,h\in H$,
\begin{equation*}
\langle T_{\lambda,y}u,T_{\lambda,y}h\rangle_H =\lambda^{2\alpha+2-d}
\int_\Sigma\nabla u\cdot\nabla h\dd \mu =\ip{u}{h}_H.
\end{equation*}
In particular,
\[
\norm{T_{\lambda,y}u}_H=\norm u_H.
\]
Similarly,
\begin{equation*}
\norm{T_{\lambda,y}u}_{L^{2^*}(\mu)}^{2^*}
= \lambda^{\alpha 2^*-d}
\int_\Sigma |u|^{2^*}\dd \mu
=\norm u_{L^{2^*}(\mu)}^{2^*}.
\end{equation*}
To identify the inverse, we use the composition law
\[
\begin{aligned}
   (T_{\lambda,y}T_{\rho,z} u)(x,t)
&= \lambda^{\alpha} (T_{\rho,z} u)(\lambda (x-y),\lambda t)\\&
= (\lambda\rho)^{\alpha}u(\rho\lambda(x-y)-\rho z,\rho \lambda t)\\ &
= (T_{\lambda \rho,y+z/\lambda} u) (x,t). 
\end{aligned}
\]
Thus $T_{\lambda,y}T_{\rho,z} = T_{\lambda \rho,y+z/\lambda}$, and
\[
T_{1/\lambda,-\lambda y} T_{\lambda,y} = T_{\lambda,y} T_{1/\lambda,-\lambda y}  = T_{1,0} = \mathrm{Id}.
\]
The definition of $\M$ clearly gives $T_{\lambda,y}\mathcal M=\mathcal M$.

Since the Sobolev deficit $\delta$ is defined in terms
of the squared $H$ and $L^{2^*}(\mu)$ norms, their invariance implies
\[
\delta(T_{\lambda,y}u)=\delta(u).
\]
Since $T_{\lambda,y}\mathcal M=\mathcal M$ and
$T_{\lambda,y}$ is an isometry of $H$,
\[
\begin{aligned}
\dist_H(T_{\lambda,y}u,\mathcal M)
&=\inf_{U\in\mathcal M}
  \norm{T_{\lambda,y}u-T_{\lambda,y}U}_H\\
&=\inf_{U\in\mathcal M}\norm{u-U}_H
=\dist_H(u,\mathcal M).
\end{aligned}
\]
The normalization identities for $v_{\lambda,y}$ follow
from Proposition~\ref{prop:bubble-new} and the isometry
properties established above. 

Applying the weak equation for $v$ with
$\widetilde h=T_{\lambda,y}^{-1}h$ and changing variables,
we obtain
\begin{equation*}
\langle v_{\lambda,y},h\rangle_H
=\langle v,\widetilde h\rangle_H
=S^{-2}\int_\Sigma v^{2^*-1}\widetilde h\dd\mu
=S^{-2}\int_\Sigma v_{\lambda,y}^{2^*-1}h\dd\mu.
\end{equation*}

\end{proof}

\subsection{Compact embedding and the linearized operator}\label{sec:operator-new}

\begin{lemma}\label{lem:poinc-1}
For every $V\in L^{2^*}(\Sigma,\mu)$ and $h\in H$,
\[
\int_\Sigma |V|^{2^*-2}|h|^2\dd\mu
\leq
\norm V_{2^*}^{2^*-2}\norm h_{2^*}^2
\leq
S^2\norm V_{2^*}^{2^*-2}\norm h_H^2.
\]
\end{lemma}

\begin{proof}
Apply H\"older's inequality with conjugate exponents
$2^*/(2^*-2)$ and $2^*/2$, followed by
\eqref{eq:w-sobolev}.
\end{proof}

\begin{proposition}\label{cor:compact-embed}
For each fixed positive normalized bubble $v_{\lambda,y}$, define $K_{v_{\lambda,y}}=L^2(v_{\lambda,y}^{2^*-2}\dd\mu)$. Then the inclusion
\[
H\hookrightarrow K_{v_{\lambda,y}}
\]
is continuous, compact, and has dense range.
\end{proposition}

The proof is given in Appendix~\ref{app:compactness}.

\begin{definition}\label{def:operator}
Fix a positive normalized bubble $v$, and let $K_v:=L^2\bigl(v^{2^*-2}\dd \mu\bigr)$.
We define the operator
\[
\mathcal L_v:D(\mathcal L_v)\subset K_v\longrightarrow K_v
\]
as follows: a function $u\in H$ belongs to $D(\mathcal L_v)$
if there exists $f\in K_v$ such that
\begin{equation}\label{eq:def-weakform}
   \int_\Sigma \nabla u\cdot\nabla h\dd \mu
=
\int_\Sigma f h\,v^{2^*-2}\dd \mu
\qquad\text{for every }h\in H. 
\end{equation}
For such a function $u$, we set $\mathcal L_vu:=f$.
The function $f$ is uniquely determined because $H$ is dense
in $K_v$.
\end{definition}

\begin{proposition}\label{prop:compact-L}
Fix a positive normalized bubble $v$.
The operator
\[
\mathcal L_v:D(\mathcal L_v)\subset K_v\longrightarrow K_v,
\]
defined by~\eqref{eq:def-weakform}, is self-adjoint,
and its domain is dense in $K_v$. For every $u\in D(\mathcal L_v)$,
\[
(\mathcal L_vu,u)_{K_v}
=\norm{u}_H^2
\ge S^{-2}\norm{u}_{K_v}^2.
\]
For each $f\in K_v$, there exists a unique
$u\in D(\mathcal L_v)$ such that $\mathcal L_vu=f$.
The resulting inverse operator
$\mathcal L_v^{-1}:K_v\to K_v$ is compact and satisfies
\[
\norm{\mathcal L_v^{-1}f}_{K_v}
\le S^2\norm{f}_{K_v}.
\]
The form domain of $\mathcal L_v$ is exactly $H$; that is, $D(\mathcal L_v^{1/2})=H$ and
\[
\norm{\mathcal L_v^{1/2}u}_{K_v}^2=\norm u_H^2
\]
for every $u \in H$.
\end{proposition}

The proof is given in Appendix~\ref{app:form-operator}.

\subsection{Differentiability of the Sobolev deficit}

\begin{proposition}[Variations]\label{prop:variations-new}
The functional
\[
F:H\setminus\{0\}\longrightarrow\R,
\qquad
F(u):=\norm{u}_{L^{2^*}(\Sigma,\mu)}^2
=\left(\int_\Sigma |u|^{2^*}\dd\mu\right)^{2/2^*}
\]
is twice continuously Fr\'echet differentiable, where the continuity of $D^2F$ is understood in the operator
norm on bounded bilinear forms on $H$.
For $u\in H\setminus\{0\}$ and $h\in H$, set
\[
\begin{aligned}
A=A(u)
&:=\int_\Sigma |u|^{2^*}\dd \mu,\\
B=B(u,h)
&:=\int_\Sigma |u|^{2^*-2}u h\dd \mu,\\
C=C(u,h)
&:=\int_\Sigma |u|^{2^*-2}h^2\dd \mu.
\end{aligned}
\]

Then
\begin{align*}
 DF(u)[h]&=2A^{2/2^*-1}B,\\
 D^2F(u)[h,h]&=2(2^*-1)A^{2/2^*-1}C+2(2-2^*)A^{2/2^*-2}B^2.
\end{align*}
At the positive normalized bubble $v$,
\begin{equation}\label{eq:hessian-new}
 \tfrac12D^2\delta(v)[h,h]=\norm h_H^2
 -(2^*-1)S^{-2}\int v^{2^*-2}h^2\dd\mu
 +(2^*-2)S^{-2}\left(\int v^{2^*-1}h\dd\mu\right)^2.
\end{equation}
\end{proposition}

\begin{proof}
Set
\[
G(u):=\int_\Sigma |u|^{2^*}\dd \mu.
\]
Differentiation along fixed directions gives
\[
DG(u)[h]
=2^*\int_\Sigma |u|^{2^*-2}uh\dd \mu,\qquad D^2G(u)[h,k]
=2^*(2^*-1)\int_\Sigma |u|^{2^*-2}hk\dd \mu,
\]
for every $h,k \in H$. H\"older's inequality gives
\[
|D^2G(u)[h,k]|
\le 2^*(2^*-1)\norm u_{L^{2^*}(\mu)}^{2^*-2}
             \norm h_{L^{2^*}(\mu)}\norm{k}_{L^{2^*}(\mu)}.
\]
Since the map $u\longmapsto |u|^{2^*-2}$ is continuous from $L^{2^*}(\mu)$ into $L^{2^*/(2^*-2)}(\mu)$, $G$ is twice continuously Fr\'echet differentiable on $L^{2^*}(\mu)$ and its restriction to $H$ has the same derivative formulas. 
We conclude that $F\in C^2(H\setminus\{0\})$ because it is the composition of the positive function $G$ with the smooth map $s\mapsto s^{2/2^*}$. Fix $u$ in $H\setminus \{0\}$ and write $F(u)=G(u)^{2/2^*}$. The chain rule yields
\[
DF(u)[h]
=\frac{2}{2^*} G(u) ^{2/2^*-1} DG(u)[h]=2A^{2/2^*-1}B,
\]
and
\[
\begin{aligned}
D^2F(u)[h,h]&=\frac{2}{2^*}\left (\frac{2}{2^*}-1\right )G(u)^{2/2^* -2}DG(u)[h]DG(u)[h]+\frac{2}{2^*} G(u) ^{2/2^*-1} D^2G(u)[h,h]\\
&=\frac{2}{2^*}\left(\frac{2}{2^*}-1\right)
 A^{2/2^*-2}(2^*)^2B^2+\frac{2}{2^*}A^{2/2^*-1}2^*(2^*-1)C\\
&=2(2^*-1)A^{2/2^*-1}C
+2(2-2^*)A^{2/2^*-2}B^2.
\end{aligned}
\]
Finally, 
\[
\begin{aligned}
   \frac{1}{2}D^2\delta(u)[h,h] &= \frac{1}{2}D^2\left (\norm{\cdot}^2_H-S^{-2}F\right)(u)[h,h]\\
   &=\frac{1}{2} \left (2\norm h^2_H - S^{-2}D^2F(u)[h,h]\right )\\
   &=\norm h^2_H -(2^*-1)S^{-2}A^{2/2^*-1}C+(2^*-2)S^{-2}A^{2/2^*-2}B^2.
\end{aligned}
\]
At $u=v$, we have $A=G(v)=1$, and hence
\[
\begin{aligned}
   \frac{1}{2} D^2 \delta(v)[h,h] 
   &=\norm h^2_H -(2^*-1)S^{-2}C(v,h)+(2^*-2)S^{-2}B(v,h)^2\\
   &=\norm h^2_H -(2^*-1)S^{-2}\int v^{2^*-2}h^2\dd\mu +(2^*-2)S^{-2}\left(\int v^{2^*-1}h\dd\mu\right)^2.
\end{aligned}
\]
\end{proof}

\section{Spectral analysis and the sharp spectral gap}\label{sec:complete-spec}

\subsection{Conformal reduction to the weighted spherical orthant}\label{sec:spectrum-new}

We transfer the eigenvalue problem at the normalized bubble
\[
v(x,t)=\bigl(k+|x|^2+|t|^2\bigr)^{-\alpha},
\]
to the spherical orthant, where weighted harmonic polynomials give the complete spectrum. Let
\[
\sphere
:=\left\{
(\xi,\zeta,\eta)\in\mathds S^n:
\eta_j\ge0,\quad j=1,\ldots,M
\right\},
\]
and denote its interior relative to $\mathds S^n$ by $({\sphere})^\circ$.

Let $C^\infty(\sphere)$ denote the restrictions to
$\sphere$ of smooth functions on $\mathds S^n$,
and let $\dd\sigma$ be the standard surface measure
on $\mathds S^n$. Define $\mathcal W$ as the completion of $C^\infty(\sphere)$ in the energy norm
\begin{equation}\label{eq:form-norm-energy}
\Es(f)^{1/2}=
\norm f_{\mathcal W}
:=
\left(\int_{\sphere}
\left[
|\nabla_{\mathds S}f|^2
+\frac{d(d-2)}{4}|f|^2
\right]\dd\sigma_a\right)^{1/2},
\end{equation}
where $\nabla_{\mathds S}$ is the tangential gradient on $\mathds S^{n}$ and $\dd \sigma_a=\eta_1^{a_1}\dots\eta_M^{a_M}\dd \sigma$.
Note that $\mathcal W \hookrightarrow L^2(\sphere,\dd\sigma_a)$.
Indeed, every sequence $(f_j)_{j\in\mathds N}$ of smooth functions that is Cauchy in the norm~\eqref{eq:form-norm-energy} has limits
\[
f_j\to f
\quad\text{in }L^2(\sphere,\dd\sigma_a),
\qquad
\nabla_{\mathds S}f_j\to G
\quad\text{in }L^2(\sphere,\dd\sigma_a;\R^{n+1}).
\]
On compact subsets of $({\sphere})^\circ$, the weight is
bounded above and below by positive constants.
Passing to the limit in the local weak derivative identities gives $G=\nabla_{\mathds S}f$.
If $f=0$, then $G=0$ $\sigma_a$-almost everywhere on $\sphere$, and $\norm{f_j}_{\mathcal W}\to0$. We identify $\mathcal W$ with its image in $L^2(\sphere,\dd\sigma_a)$, endowed with the form norm~\eqref{eq:form-norm-energy}.

\begin{lemma}[The conformal identity]
\label{lem:sphere-form-new}
Consider the map $\Phi:\R^{n} \to \mathds S^n$
\begin{equation}
\label{eq:stereographic-new}
\Phi(x,t)
=
(\xi,\zeta,\eta)
=
\left(
\frac{2\sqrt{k}\,x}{k+|x|^2+|t|^2},
\frac{|x|^2+|t|^2-k}{k+|x|^2+|t|^2},
\frac{2\sqrt{k}\,t}{k+|x|^2+|t|^2}
\right).
\end{equation}
For $f \in C^{\infty}(\sphere)$, define $h: \Sigma \to \R$ by
\[
h=v(f\circ\Phi |_{\Sigma}).
\]
 Then $h \in H$ and the following identities hold:
\begin{align}
\norm h_{K_v}^2
&=
(2\sqrt{k})^{-d}
\int_{\sphere}|f|^2\dd\sigma_a,
\label{eq:sphere-mass-new}\\
\norm h_H^2
&=
(2\sqrt{k})^{-d}
\left[
d(d-2)k\int_{\sphere}|f|^2\dd\sigma_a
+
4k\int_{\sphere}
|\nabla_{\mathds S}f|^2\dd\sigma_a
\right].
\label{eq:sphere-form-new}
\end{align}
The map $\mathcal J: C^{\infty}(\sphere) \to H$
\[
\mathcal Jf:=v(f\circ\Phi|_{\Sigma})
\]
extends uniquely to a bounded linear bijection
$\mathcal J:\mathcal W\to H$, with
\begin{equation}\label{eq:isometry-J}
\norm{\mathcal Jf}_H^2
=
4k(2\sqrt{k})^{-d}\norm{f}_{\mathcal W}^2.  
\end{equation}
Identities~\eqref{eq:sphere-mass-new} and~\eqref{eq:sphere-form-new} remain valid for every $f\in\mathcal W$.
\end{lemma}

\begin{proof}
Let
\[
\Omega =\Omega(x,t):=\frac{2\sqrt{k}}{k+r^2},
\]
where $r^2:=|x|^2+|t|^2$. It is clear that the restriction $\Phi|_{\Sigma}$ is a smooth diffeomorphism onto $({\sphere})^{\circ}$, with inverse
\[
\Phi^{-1}(\xi,\zeta,\eta)
=
\left(
\frac{\sqrt{k}\,\xi}{1-\zeta},
\frac{\sqrt{k}\,\eta}{1-\zeta}
\right),
\qquad
(\xi,\zeta,\eta)\in({\sphere})^{\circ}.
\]
The map $\Phi$ is conformal, with surface Jacobian $\Omega^{n}$. Consequently,
\[
\Phi^*(\mathrm{d}\sigma_a)
=\Omega^{n+\sum_{i}a_i}\dd\mu
=(2\sqrt{k})^d v^{2^*}\dd\mu.
\]
Let $F=f\circ\Phi|_{\Sigma}$. Then $F$ is bounded and conformality gives
\[
|\nabla F|^2
=
\Omega^2
\left(
|\nabla_{\mathds S}f|^2\circ\Phi|_{\Sigma}
\right)\le C\Omega^2.
\]
Therefore both $vF$ and $vF^2$ belong to $H$.
Equation~\eqref{eq:euler-lagrange-1} gives
\[
\int_\Sigma \nabla v\cdot\nabla\psi\dd\mu
= d(d-2)k \int_\Sigma v^{2^*-1}\psi\dd\mu,\qquad \psi \in H.
\]
Taking $\psi=vF^2$ and using the pointwise identity
\[
\nabla v\cdot\nabla(vF^2)=|\nabla(vF)|^2-v^2|\nabla F|^2,
\]
we obtain
\[
\begin{aligned}
\norm h^2_H=\norm{\mathcal J f}^2_H=\norm{vF}_H^2 &=
d(d-2)k \int_\Sigma v^{2^*} F^2 \dd \mu + \int_\Sigma v^2|\nabla F|^2 \dd \mu\\
&= d(d-2)k \int_{\sphere} v^{2^*}\,|f|^2\,\Omega^{-d}\dd \sigma_a + \int_{\sphere} v^2\,\Omega^2|\nabla_{\mathds S} f|^2\,\Omega^{-d}\dd \sigma_a\\
&=d(d-2)k \int_{\sphere} (2\sqrt{k})^{-d} |f|^2\dd \sigma_a + \int_{\sphere} 4kv^{2^*}\,|\nabla_{\mathds S} f|^2\,\Omega^{-d}\dd \sigma_a\\
&=(2\sqrt{k})^{-d} \left (d(d-2)k \int_{\sphere}|f|^2\dd \sigma_a + 4k\int_{\sphere} \,|\nabla_{\mathds S} f|^2\dd \sigma_a\right)\\
&= 4k (2\sqrt{k})^{-d} \norm{f}_{\mathcal W}^2,
\end{aligned}
\]
because $v^2\Omega^2=4kv^{2^*}$ and $v^{2^*}\Omega^{-d}=(2\sqrt{k})^{-d}$.
Similarly,
\[
\begin{aligned}
    \norm h^2_{K_v}=\norm{\mathcal J f}_{K_v}^2= \norm {vF}_{K_v}^2&=
     \int_\Sigma v^{2^*} F^2 \dd \mu\\
     &= \int_{\sphere}v^{2^*}\,|f|^2\,\Omega^{-d}\dd \sigma_a\\
     &= (2\sqrt{k})^{-d}\int_{\sphere}\,|f|^2 \dd \sigma_a.
\end{aligned}
\]
Given $f\in\mathcal W$, let $(f_m)$ be a sequence of smooth functions with $f_m\to f$ in $\mathcal W$. We have that $(\mathcal J f_m)$ is a Cauchy sequence in $H$. Let $\mathcal Jf:=\lim_{m\to\infty}\mathcal Jf_m$. Thus $\mathcal J$ extends uniquely to a bounded linear map from $\mathcal W$ into $H$, and
\[
\norm{\mathcal Jf}_H^2
=
4k(2\sqrt{k})^{-d}\norm{f}_{\mathcal W}^2,
\qquad f\in\mathcal W.
\]
In particular, $\mathcal J$ is injective and the range is closed. 

Given $h=\psi|_\Sigma\in\Damb$, where $\psi\in C_c^\infty(\R^n)$, let $P_+=(\mathbf0,1,\mathbf0)\in\mathds S^n$ and define
\[
f=\bigl[(k+|\cdot|^2)^\alpha\psi\bigr]\circ\Phi^{-1}
\qquad\text{on }\mathds S^n\setminus\{P_+\}.
\]
Since $\psi$ has compact support, $f$ vanishes near $P_+$ and extends smoothly to the whole sphere. Its restriction to $\sphere$ satisfies $\mathcal J(f|_{\sphere})=h$. Thus the closed range of $\mathcal J$ contains $\Damb$, which is dense in $H$. Therefore $\mathcal J(\mathcal W)=H$.

For each $f\in\mathcal W$, let $(f_j)$ be a sequence of smooth functions converging to $f$ in $\mathcal W$. Then
\[
f_j\to f
\quad\text{in }L^2(\sphere,\dd\sigma_a),
\qquad
\nabla_{\mathds S}f_j\to\nabla_{\mathds S}f
\quad\text{in }L^2(\sphere,\dd\sigma_a;\R^{n+1}).
\]
Since $\mathcal Jf_j\to\mathcal Jf$ in $H$, we conclude~\eqref{eq:sphere-form-new}. The continuous embedding $H\hookrightarrow K_v$ likewise allows passage to the limit in~\eqref{eq:sphere-mass-new}.
\end{proof}

\begin{remark}\label{rem:conformal-op}
We can use the same change of variables as in the proof of Lemma~\ref{lem:sphere-form-new} to show that 
\[
\mathcal J:L^2(\sphere,\dd\sigma_a)\longrightarrow K_v
\]
is a bounded linear bijection. The diagram
\[
\begin{array}{ccc}
\mathcal W
& \xrightarrow{\ \mathcal J\ } & H\\[2mm]
\big\downarrow && \big\downarrow\\[2mm]
L^2(\sphere,\dd\sigma_a)
& \xrightarrow{\ \mathcal J\ } & K_v
\end{array}
\]
commutes, with continuous vertical inclusions and
bijective horizontal maps.

Define
\[
\Es(f,\varphi)
:=
\int_{\sphere}
\left(
\nabla_{\mathds S}f\cdot\nabla_{\mathds S}\varphi
+\frac{d(d-2)}4 f\varphi
\right)\dd\sigma_a,
\qquad f,\varphi\in\mathcal W.
\]
Let $f\in\mathcal W$. Then $\mathcal Jf\in D(\mathcal L_v)$
if and only if there exists $g\in L^2(\sphere,\dd\sigma_a)$
satisfying
\[
\Es(f,\varphi)
=
\int_{\sphere}g\varphi\dd\sigma_a
\qquad\text{for every }\varphi\in\mathcal W.
\]
The corresponding operator value is
\[
\mathcal L_v(\mathcal Jf)=4k\,\mathcal Jg.
\]
This characterization follows from the identities~\eqref{eq:sphere-mass-new} and~\eqref{eq:sphere-form-new} and the definition of
$\mathcal L_v$.
\end{remark}

\subsection{Weighted spherical harmonics}\label{sec:w-sphere-harmonics}

\begin{lemma}\label{lem:polynomial-new}
Let $\mathcal P_\ell$ be the space of real homogeneous polynomials of degree $\ell$ on $\R^{n+1}$ that are even in each of the last $M$ coordinates. Set $\mathcal P_\ell=\{0\}$ when $\ell<0$. For $(\xi,\zeta,\eta) \in  \R^N \times \R \times \R^M$, define the operator
\[
\mathscr D:\mathcal P_\ell \to \mathcal P_{\ell-2},\qquad \mathscr D
=
\Delta_{\xi,\zeta,\eta}
+
\sum_{j=1}^M
a_j\frac{1}{\eta_j}\partial_{\eta_j},
\]
and the sets
\[
\mathscr H_\ell
=
\{P\in\mathcal P_\ell:\mathscr DP=0\},
\qquad
\mathcal Y_\ell
=
\{P|_{\sphere}:P\in\mathscr H_\ell\}.
\]
Then
\begin{equation}
\label{eq:spherical-weak-new}
\int_{\sphere}
\nabla_{\mathds S}p\cdot
\nabla_{\mathds S}g\dd\sigma_a
=
\ell(\ell+d-1)
\int_{\sphere}pg\dd\sigma_a,\qquad p\in\mathcal Y_\ell, g \in \mathcal W,
\end{equation}
and the span of the spaces $\mathcal Y_{\ell}$ is dense in $L^2(\sphere,\mathrm{d}\sigma_a)$.
\end{lemma}

\begin{proof}
For $\theta=(\xi,\zeta,\eta)\in(\sphere)^\circ$, set
\[
\widetilde w(\theta):=\prod_{j=1}^M\eta_j^{a_j},
\qquad
\dd\sigma_a=\widetilde w\dd\sigma.
\]
The operator $\mathscr D$ in polar coordinates is
\[
\mathscr D
=
\partial_R^2+\frac dR\partial_R
+\frac1{R^2}\Delta_{\mathds S,a},
\]
where for smooth $f$
\[
\Delta_{\mathds S,a}f
=
\widetilde w(\theta)^{-1}
\diver_{\mathds S}
\left(
\widetilde w(\theta)\nabla_{\mathds S}f
\right)
\qquad\text{in }(\sphere)^\circ.
\]
Given $P\in\mathscr H_\ell$, we have
\[
0=\mathscr DP
=
R^{\ell-2}
\left[
\ell(\ell+d-1)p+\Delta_{\mathds S,a}p
\right],
\]
where $P(R\theta)=R^\ell p(\theta)$ for $p=P|_{\sphere}$. Thus
\begin{equation}\label{eq:laplace-p}
-\Delta_{\mathds S,a}p
=
\ell(\ell+d-1)p.  
\end{equation}
For sufficiently small $\varepsilon>0$, consider
\[
{\sphere}_{\varepsilon}
=\sphere \cap 
\{(\xi,\zeta,\eta)\in\R^N\times\R\times(0,\infty)^M:\eta_j>\varepsilon
\text{ for every }j\}.
\]
For the homogeneous polynomial $P$, we have $\nabla_{\mathds S}p= \nabla P-\ell P\theta$. Therefore
\[
\partial_{\nu_j}p
=
-\frac{\partial_{\eta_j}P-\ell\eta_jP}
       {\sqrt{1-\eta_j^2}}.
\]
At $\{\eta_j=\varepsilon\}$ evenness of $P$ in $\eta_j$ gives
\[
|\partial_{\nu_j}p|
\leq C\varepsilon.
\]
Fix $g\in C^\infty(\sphere)$. Since $g$ is bounded,
$0\leq\eta_i^{a_i}\leq1$, and the sections
$\{\eta_j=\varepsilon\}$ have uniformly bounded surface
area, the weighted boundary integral over this face
has absolute value at most $C\varepsilon^{a_j+1}$,
where $C$ is independent of $\varepsilon$.
Equation~\eqref{eq:laplace-p} and integration by parts on ${\sphere}_{\varepsilon}$ yield
\[
\begin{aligned}
\int_{{\sphere}_{\varepsilon}}
\nabla_{\mathds S}p\cdot
\nabla_{\mathds S}g\dd\sigma_a
&= -\int_{{\sphere}_{\varepsilon}}\Delta_{\mathds S,a}p g \dd \sigma_a + \int_{\partial{\sphere}_\varepsilon}
g\,\partial_\nu p\,\widetilde w(\theta)\dd \mathcal H^{n-1}(\theta)\\
&=\ell(\ell+d-1)
\int_{{\sphere}_{\varepsilon}}pg\dd\sigma_a+
\int_{\partial{\sphere}_\varepsilon}
g\,\partial_\nu p\,\widetilde w(\theta)\dd \mathcal H^{n-1}(\theta).
\end{aligned}
\]
The boundary term tends to zero and the volume integrals converge by the dominated convergence theorem, since the functions and their tangential derivatives are bounded. This proves \eqref{eq:spherical-weak-new} for smooth $g$. Since both sides are continuous in the $\mathcal W$ norm, the identity extends by density to $\mathcal W$.

The product rule gives
\begin{equation}
\label{eq:radial-polynomial-new}
\mathscr D(R^{2j}Q)=R^{2j}\mathscr DQ+2j(2\ell-2j+d-1)R^{2j-2}Q,\qquad Q \in \mathcal P_{\ell-2j}.
\end{equation}
Given $P\in\mathcal P_\ell$, put
$m=\lfloor\ell/2\rfloor$ and set
\[
c_0=1,
\qquad
c_j
=
-\frac{c_{j-1}}
{2j(2\ell-2j+d-1)},
\quad 1\leq j\leq m,
\]
and define
\[
\Pi_\ell P=\sum_{j=0}^{m}c_jR^{2j}\mathscr D^jP.
\]
Note that $\Pi_\ell P \in \mathscr H_\ell$. Indeed, by~\eqref{eq:radial-polynomial-new}, the coefficient of $R^{2j-2}\mathscr D^jP$ in $\mathscr D\Pi_\ell P$ is
\[
c_{j-1}+2j(2\ell-2j+d-1)c_j=0,
\]
and $\mathscr D^{m+1}P=0$. Since $P-\Pi_\ell P \in R^2 \mathcal P_{\ell-2}$, induction on $\ell$ gives the decomposition
\[
P = \sum_{j=0}^{\lfloor\ell/2\rfloor}
R^{2j}P_{\ell-2j}^{\rm harm},
\qquad
P_{\ell-2j}^{\rm harm}\in\mathscr H_{\ell-2j}.
\]
The restriction of every polynomial in $\mathcal P_\ell$ belongs to the span of $\mathcal Y_{\ell-2j}$, $0\le j\le\lfloor\ell/2\rfloor$. Since $\eta_j\geq0$ on $\sphere$, the functions $\xi_1,\ldots,\xi_N,\zeta,\eta_1^2,\ldots,\eta_M^2$
separate points and generate a unital algebra of even polynomial
restrictions, without imposing any boundary condition on the functions to be approximated in $L^2(\sphere,\dd\sigma_a)$.
The Stone--Weierstrass theorem gives their uniform density in $C(\sphere)$, which is dense in $L^2(\sphere,\dd\sigma_a)$.
Therefore the span of the spaces $\mathcal Y_\ell$ is dense in $L^2(\sphere,\dd\sigma_a)$.

For $p\in\mathcal Y_\ell$ and
$g\in\mathcal Y_m$, applying
\eqref{eq:spherical-weak-new} gives
\[
\bigl[\ell(\ell+d-1)-m(m+d-1)\bigr]
\int_{\sphere}pg\dd\sigma_a=0.
\]
The numbers $\ell(\ell+d-1)$ are strictly increasing for $\ell\geq0$. The spaces $\mathcal Y_\ell$ corresponding to distinct degrees are therefore orthogonal. It follows that the polynomial decomposition is a direct sum. 
\end{proof}
This places $\mathcal{Y}_{\ell}$ within the general framework of $\mathds{Z}_2^M$-invariant $h$-harmonics on the sphere; see Dunkl and Xu~\cite{DunklXu2014}.
\subsection{Spectrum, eigenspaces, and multiplicities}\label{sec:w-full-spec}

\begin{proof}[Proof of Theorem~\ref{thm:spectral-decomp}]
Let $p\in\mathcal Y_\ell \subset \mathcal W$ and set
\[
u=\mathcal Jp=v(p\circ\Phi) \in H.
\]
By Lemma~\ref{lem:sphere-form-new}, every $h\in H$ has the
form $h=\mathcal Jg$ for a unique $g\in\mathcal W$.
Polarizing the two identities in that lemma gives
\[
\begin{aligned}
\langle\mathcal Jp,\mathcal Jg\rangle_H
&=
(2\sqrt{k})^{-d}
\left[
d(d-2)k\int_{\sphere}pg\dd \sigma_a
+
4k\int_{\sphere}
\nabla_{\mathds S}p\cdot
\nabla_{\mathds S}g\dd \sigma_a
\right],\\
(\mathcal Jp,\mathcal Jg)_{K_v}
&=
(2\sqrt{k})^{-d}
\int_{\sphere}pg\dd \sigma_a.
\end{aligned}
\]
Using~\eqref{eq:spherical-weak-new}, we obtain
\[
\ip{u}{h}_H 
=
[kd(d-2)+4k\ell(\ell+d-1)](u,h)_{K_v}
=
\Gamma_\ell(u,h)_{K_v},
\qquad h\in H.
\]
Therefore, $u\in D(\mathcal L_v)$, $\mathcal L_vu=\Gamma_\ell u$ and
\begin{equation}\label{eq:inclusion-1}
    \bigl\{v(p\circ\Phi):p\in\mathcal Y_\ell\bigr\} \subset \ker(\mathcal L_v-\Gamma_\ell I).
\end{equation}
Choose an orthonormal basis of each $\mathcal Y_\ell$
in $L^2(\sphere,\dd\sigma_a)$.
By Lemma~\ref{lem:polynomial-new},
Remark~\ref{rem:conformal-op}, and
\eqref{eq:sphere-mass-new}, their images under
$(2\sqrt{k})^{d/2}\mathcal J$ form an orthonormal
basis of $K_v$ consisting of eigenfunctions.

Let $u$ be a nonzero eigenfunction with eigenvalue $\gamma$. For each basis eigenfunction $e$ corresponding to degree $\ell$, self-adjointness gives
\[
(\gamma-\Gamma_\ell)(u,e)_{K_v}=0.
\]
If $\gamma\notin\{\Gamma_\ell:\ell\ge0\}$, completeness would imply $u=0$. If $\gamma=\Gamma_\ell$, all coefficients corresponding to degrees different from $\ell$ vanish. Since $\mathcal Y_\ell$ is finite dimensional, it follows that $u=\mathcal Jp$ for some $p\in\mathcal Y_\ell$. Hence
\begin{equation}\label{eq:inclusion-2}
 \ker(\mathcal L_v-\Gamma_\ell I) \subset \bigl\{v(p\circ\Phi):p\in\mathcal Y_\ell\bigr\}.   
\end{equation}
The inclusions~\eqref{eq:inclusion-1} and~\eqref{eq:inclusion-2} give the full characterization~\eqref{eq:spectral-eigenspaces}. For every $\ell\ge0$, the polynomial $\operatorname{Re}(\xi_1+i\zeta)^\ell$ belongs to $\mathscr H_\ell$ and has nonzero restriction to $\sphere$. Hence every $\Gamma_\ell$ is an eigenvalue.

For $\ell=0$, 
\[
\Gamma_0=d(d-2)k=S^{-2},
\qquad
\ker(\mathcal L_v-\Gamma_0 I)=\Span\{v\}.
\]
For $\ell=1$, the homogeneous polynomials in $\mathcal P_{1}$ are precisely the linear combinations of $\xi_1,\ldots,\xi_N,\zeta$, all of which are annihilated by $\mathscr D$. Consequently,
\[
\mathcal Y_1
=
\Span\{\xi_1|_{\sphere},\ldots,\xi_N|_{\sphere},
       \zeta|_{\sphere}\},
\qquad
\dim\mathcal Y_1=N+1.
\]
The corresponding eigenvalue is
\[
\Gamma_1=d(d+2)k=(2^*-1)S^{-2}.
\]
By the definition of $\Phi$,
\[
\begin{aligned}
\mathcal J(\xi_i|_{\sphere})
&=v(\xi_i \circ \Phi)=2\sqrt{k}\,x_i(k+r^2)^{-d/2}=\frac{2\sqrt{k}}{d-2}
\left.\partial_{y_i}v_{1,y}\right|_{y=0},
\qquad 1\leq i\leq N,\\
\mathcal J(\zeta|_{\sphere})
&=v(\zeta \circ \Phi)=(r^2-k)(k+r^2)^{-d/2}
=-\frac1\alpha
  \left.\partial_\lambda v_{\lambda,0}\right|_{\lambda=1}.
\end{aligned}
\]
Thus the eigenspace associated with $\Gamma_1$ consists exactly of the translation and dilation modes in~\eqref{eq:second-eigenvalue}.

Since the eigenvalues in~\eqref{eq:distinct-eigenvalues} are strictly increasing with $\ell$, the next distinct eigenvalue is
\[
\Gamma_2=k(d+2)(d+4),
\]
which proves~\eqref{eq:third-eigenvalue}.
Finally, if $\mathcal L_vu=\gamma u$, then, for every $\varphi\in H$,
\[
\begin{aligned}
\langle T_{\lambda,y}u,T_{\lambda,y}\varphi\rangle_H
&=\langle u,\varphi\rangle_H\\
&=\gamma(u,\varphi)_{K_v}\\
&=\gamma(T_{\lambda,y}u,T_{\lambda,y}\varphi)_{K_{v_{\lambda,y}}},
\end{aligned}
\]
so $\mathcal L_{v_{\lambda,y}}(T_{\lambda,y}u)
=\gamma T_{\lambda,y}u$. Applying the inverse transformation gives the converse. Thus $T_{\lambda,y}$ maps each eigenspace of $\mathcal L_v$ bijectively onto the corresponding eigenspace of $\mathcal L_{v_{\lambda,y}}$. The eigenvalues and their multiplicities are therefore independent of the center and scale of the normalized positive bubble.

\end{proof}

\begin{remark}[Spectral multiplicities]
\label{rem:spectral-multiplicities}
The direct decomposition gives
\[
\mathcal P_\ell=\mathscr H_\ell\oplus R^2\mathcal P_{\ell-2}.
\]
Since restriction to the spherical domain identifies
$\mathscr H_\ell$ with $\mathcal Y_\ell$, it follows that
\[
\dim\mathcal Y_\ell
=
\dim\mathcal P_\ell-\dim\mathcal P_{\ell-2}.
\]

Each unrestricted variable contributes a factor
$(1-z)^{-1}$ to the generating function for
$\dim\mathcal P_\ell$, whereas each even variable contributes $(1-z^2)^{-1}$. Consequently,
\[
\sum_{\ell=0}^{\infty}
(\dim\mathcal P_\ell)z^\ell
=
\frac{1}{(1-z)^{N+1}(1-z^2)^M}.
\]
Multiplying by $1-z^2$ gives
\begin{equation}
\label{eq:spectral-multiplicity-series}
\sum_{\ell=0}^{\infty}
\bigl(\dim\mathcal Y_\ell\bigr)z^\ell
=
\frac{1}{(1-z)^{N+1}(1-z^2)^{M-1}}.
\end{equation}
In particular, for $M\geq 2$,
\[
\dim\mathcal Y_\ell
=
\sum_{j=0}^{\lfloor\ell/2\rfloor}
\binom{M+j-2}{j}
\binom{N+\ell-2j}{N},
\qquad \ell\geq 0,
\]
whereas for $M=1$ this reduces to
\[
\dim\mathcal Y_\ell=\binom{N+\ell}{N},
\qquad \ell\geq 0.
\]
\end{remark}

\subsection{The sharp transverse spectral gap}\label{sec:sharp-transverse-spec}

\begin{corollary}\label{cor:gap-new}
Let $v$ be the normalized positive bubble defined in~\eqref{eq:extrema-func}, and let $E_1$ and $E_2$ be the first and second eigenspaces of $\mathcal L_v$, respectively, as identified in Theorem~\ref{thm:spectral-decomp}. Suppose that $h\in H$ satisfies
\[
\langle h,e\rangle_H=0
\qquad\text{for every }e\in E_1\oplus E_2.
\]
Then
\[
\int_\Sigma h^2v^{2^*-2}\dd \mu\le\frac{\norm h_H^2}{k(d+2)(d+4)}.
\]
Consequently,
\[
\norm h_H^2-(2^*-1)S^{-2}\int_\Sigma h^2v^{2^*-2}\dd \mu\ge\frac{4}{d+4}\norm h_H^2.
\]
Equality holds if and only if
\[
h\in\ker\bigl(\mathcal L_v-k(d+2)(d+4)I\bigr)=\bigl\{v(p\circ\Phi):p\in\mathcal Y_2\bigr\}.
\]
\end{corollary}

\begin{proof}
Let $(e_j)$ be a $K_v$-orthonormal basis of eigenfunctions of $\mathcal L_v$, with eigenvalues $(\gamma_j)$ listed in nondecreasing order, including multiplicities. Then
\[
E_1\oplus E_2=\Span\{e_1,\ldots,e_{N+2}\}
,
\qquad
\gamma_{N+3}=k(d+2)(d+4).
\]
Set $c_j=(h,e_j)_{K_v}$. The weak eigenvalue equation, tested against $h$, gives
\[
\langle h,e_j\rangle_H
=
\gamma_j(h,e_j)_{K_v}
=
\gamma_j c_j.
\]
Since every $\gamma_j$ is positive, the assumed energy orthogonality implies
\[
c_1=\cdots=c_{N+2}=0.
\]
Parseval's identities in $K_v$ and $H$ yield
\[
\norm h_{K_v}^2
=
\sum_{j=N+3}^{\infty}|c_j|^2,
\qquad
\norm h_H^2
=
\sum_{j=N+3}^{\infty}\gamma_j|c_j|^2.
\]
Since $\gamma_j\geq k(d+2)(d+4)$ for every $j\geq N+3$, we obtain $\norm h_H^2 \geq k(d+2)(d+4)\norm h_{K_v}^2$,
proving the first inequality. Using the identity
\[
(2^*-1)S^{-2}=d(d+2)k,
\]
we obtain
\[
\begin{aligned}
\norm h_H^2-(2^*-1)S^{-2}\norm h_{K_v}^2
&\geq
\left(
1-\frac{d(d+2)k}{k(d+2)(d+4)}
\right)\norm h_H^2\\
&=
\frac{4}{d+4}\norm h_H^2.
\end{aligned}
\]
Equality holds in either inequality if and only if $c_j=0$ for every $j$ with $\gamma_j>k(d+2)(d+4)$ or, equivalently, if
\[
h \in \ker\bigl(\mathcal L_v-k(d+2)(d+4)I\bigr) =
\{v(p\circ\Phi):p\in\mathcal Y_2\},
\]
by Theorem~\ref{thm:spectral-decomp}.
\end{proof}

\section{Compactness of extremizing sequences modulo symmetries}\label{sec:conc-compact}

\subsection{Geometry of the extremal manifold}\label{sec:local-new}

\begin{lemma}\label{lem:conc-comp-1}
Let $(\lambda_j,y_j)\subset(0,\infty)\times\R^N$.
If at least one of the following conditions holds
\[
\lambda_j\longrightarrow0,
\qquad
\lambda_j\longrightarrow\infty,
\qquad
|y_j|\longrightarrow\infty,
\]
then $v_{\lambda_j,y_j}\rightharpoonup0$ in $H$.
\end{lemma}

\begin{proof}
Recall that $\alpha=(d-2)/2>0$ and set $v_j=v_{\lambda_j,y_j}$.
We have
\[
v_j(x,t)
=
\left(
\frac{\lambda_j}
{k+\lambda_j^2(|x-y_j|^2+|t|^2)}
\right)^\alpha,
\qquad
\norm{v_j}_H=S^{-1}.
\]
If $\lambda_j\to0$, then
\[
0<v_j(x,t)\leq k^{-\alpha}\lambda_j^\alpha\to0.
\]
If $\lambda_j\to\infty$, then 
\[
0<v_j(x,t)
\leq\lambda_j^{-\alpha}|t|^{-2\alpha}\to0.
\]
If $|y_j|\to\infty$, put
\[
R_j=\sqrt{|x-y_j|^2+|t|^2}\longrightarrow\infty.
\]
The inequality
\[
k+\lambda_j^2R_j^2\geq2\sqrt{k}\lambda_jR_j
\]
gives
\[
0<v_j(x,t)\leq(2\sqrt{k}R_j)^{-\alpha}\to0.
\]
In each case, $v_j(x,t)\to0$ at every point $(x,t)\in\Sigma$. Since $\norm{v_j}_{H}=S^{-1}$, the sequence $(v_j)$ is bounded in the Hilbert space $H$, so every subsequence admits a further subsequence converging weakly
in $H$. Let $v_{j_k}\rightharpoonup h$ be any such weakly convergent subsequence. 

Fix a normalized positive bubble $v$. The compact embedding
\[
H\hookrightarrow K_v
=
L^2(\Sigma,v^{2^*-2}\dd\mu)
\]
implies that $v_{j_k}\to h$ strongly in $K_v$. After passing to a further subsequence, we therefore have
$v_{j_k}\to h$ almost everywhere with respect to the measure $v^{2^*-2}\dd\mu$. The pointwise convergence $v_j\to0$ gives $h=0$ $\mu$-almost everywhere.

To conclude convergence of the full sequence, suppose
that $v_j\not\rightharpoonup0$ in $H$. Then there exist
$\varphi\in H$, $\varepsilon>0$, and a subsequence
$(v_{j_k})$ such that
\[
|\langle v_{j_k},\varphi\rangle_H|\geq\varepsilon
\qquad\text{for every }k.
\]
By boundedness, this subsequence has a further weakly
convergent subsequence, whose limit must be zero by the
preceding argument. Its inner products with $\varphi$
therefore tend to zero, a contradiction.
\end{proof}

\begin{proposition}\label{prop:dist-attainment}
The set $\M\setminus\{0\}$ is a smooth embedded submanifold of $H$ of dimension $N+2$. For every $u\in H$, there exists $U \in \mathcal M$ such that
\begin{equation}\label{eq:dist-attain}
  \norm{u-U}_H=\dist_H(u,\mathcal M).  
\end{equation}
Moreover, every nonzero nearest point $U=cv_{\lambda,y}$ satisfies
\begin{equation}\label{eq:tangent-space}
u-U\perp_H T_{U}\M,\qquad
T_{U}\M=\Span\{v_{\lambda,y},\partial_\lambda v_{\lambda,y}, \partial_{y_1}v_{\lambda,y},\ldots, \partial_{y_N}v_{\lambda,y}\}. 
\end{equation}
\end{proposition}

\begin{proof}
First, we need to show that the following parametrization
\[
\Theta:
(\R\setminus\{0\})\times(0,\infty)\times\R^N
\longrightarrow H,\qquad 
\Theta(c,\lambda,y)=cv_{\lambda,y}
\]
is a smooth embedding. Recall that
\[
v_{\lambda,y}(x,t) = \lambda^{(d-2)/2} Q_{\lambda,y}(x,t)^{(2-d)/2},
\]
where $Q_{\lambda,y}(x,t):=k+\lambda^2|x-y|^2+\lambda^2|t|^2$. Given a multi-index $\beta = (\beta_c,\beta_{\lambda},\beta_1,\dots,\beta_N)$ with $|\beta|=\beta_c+\beta_{\lambda}+\beta_1+\dots+\beta_N$, we compute
\[
[\partial^{\beta} \Theta(c,\lambda,y)] (x,t) =\frac{P(x,t)}{Q_{\lambda,y}(x,t)^{(d-2)/2+|\beta|}},
\]
where $P(x,t)$ is a polynomial of degree at most $2|\beta|$. The spatial gradient ($\nabla_{x,t}$) has denominator $Q_{\lambda,y}^{(d-2)/2+|\beta|+1}$ and a polynomial numerator of degree at most $2|\beta|+1$. For every compact subset $K$ of the parameter domain
and every fixed multi-index $\beta$, there exists
$C_{K,\beta}>0$ such that
\begin{equation}\label{eq:bound-multidx}
 |\nabla_{x,t}[\partial^{\beta} \Theta(c,\lambda,y)] (x,t)|\le C_{K,\beta}(1+|(x,t)|)^{1-d}\in L^2(\mu).   
\end{equation}
The corresponding parameter difference quotients
converge in $H$ by dominated convergence, using
the same estimate for the derivatives of order
$|\beta|+1$.
To establish the continuity of $\partial^{\beta}\Theta$, consider variations in the dilation parameter,
\begin{align}\label{eq:conv-theta}    \norm{\partial^{\beta}\Theta(c,\lambda+s,y) -\partial^{\beta}\Theta(c,\lambda,y)}_{H}&=\norm{\int_{0}^{s}\partial_{\lambda}\partial^{\beta}\Theta(c,\lambda+\tau,y)\dd\tau}_H \notag\\
    &\le |s| \sup_{|\tau|\le |s|}\norm{\partial_{\lambda}\partial^{\beta}\Theta(c,\lambda+\tau,y)}_{H} \longrightarrow0,  
\end{align}
by the fundamental theorem of calculus and equation~\eqref{eq:bound-multidx}. The same argument applies to each parameter. Consequently, $\Theta$ is smooth.

Suppose that $\Theta(c,\lambda,y)=\Theta(c',\lambda',y')$. We have that  $c$ and $c'$ have the same sign and
\[
|c|^{-2/(d-2)} \lambda \left(\frac{k}{\lambda^2}+|x-y|^2+|t|^2\right) = |c'|^{-2/(d-2)} \lambda' \left(\frac{k}{\lambda'^2}+|x-y'|^2+|t|^2\right).
\]
Comparison of the quadratic coefficients gives
\[A:=|c|^{-2/(d-2)}\lambda=|c'|^{-2/(d-2)}\lambda'>0.\]
Dividing the polynomial identity by $A$ and comparing the linear coefficients gives $y=y'$. Comparison of the constant terms then yields $k/\lambda^2=k/(\lambda')^2$. Since $k>0$ and both dilation parameters are positive, $\lambda=\lambda'$. The identity defining $A$ now gives $|c|=|c'|$. Since $c$ and $c'$ have the same sign, $c=c'$. Thus $\Theta$ is injective.

Write $r^2=|x|^2+|t|^2$. For $(a,b,z)\in\R\times\R\times\R^N$, $D\Theta(1,1,0)[a,b,z]=0$ reads
\[
a(k+r^2)^{-\alpha}
+\alpha b(k-r^2)(k+r^2)^{-\alpha-1}
+2\alpha(z\cdot x)(k+r^2)^{-\alpha-1}=0\text{ in } H.
\]
Multiplication by $(k+r^2)^{\alpha+1}$ yields
\[
k(a+\alpha b)
+(a-\alpha b)(|x|^2+|t|^2)
+2\alpha z\cdot x=0.
\]
Since this polynomial vanishes on the open set $\Sigma$, comparison of its coefficients gives
\[
a+\alpha b=0,\qquad a-\alpha b=0,\qquad z=0.
\]
For fixed $(c,\lambda,y)$ with $c\ne0$, the composition law in Lemma~\ref{lem:symmetry-new} gives
\[\Theta(ca,\lambda\rho,y+z/\lambda)=cT_{\lambda,y}\Theta(a,\rho,z).\]
Differentiate at $(a,\rho,z)=(1,1,0)$. The parameter transformation has invertible derivative, and $cT_{\lambda,y}$ is a bounded linear isomorphism of $H$. The injectivity of $D\Theta(1,1,0)$ therefore implies that of $D\Theta(c,\lambda,y)$.

Suppose that $\Theta(c_j,\lambda_j,y_j)
\longrightarrow\Theta(c,\lambda,y)$ in $H$, with $c\ne0$. Since $\norm{v_{\lambda,y}}_H=S^{-1}$, the reverse triangle inequality gives $|c_j|\to|c|$. If $(\lambda_j,y_j)$ were not contained in a compact subset, a subsequence would satisfy one of the conditions of Lemma~\ref{lem:conc-comp-1}. By boundedness of $(c_j)$, we would have $c_jv_{\lambda_j,y_j}\rightharpoonup0$, contradicting the nonzero strong limit. The parameter sequence is relatively compact in the parameter domain. Every accumulation point must equal $(c,\lambda,y)$ by continuity and injectivity of $\Theta$. Hence the full parameter sequence converges to $(c,\lambda,y)$.
Thus $\Theta$ is a smooth embedding, so $\mathcal M\setminus\{0\}$ is a smooth embedded submanifold of $H$ of dimension $N+2$. The tangent space at $\Theta(c,\lambda,y)$ is
\[
T_{cv_{\lambda,y}}\mathcal M
=
\Span\bigl\{
v_{\lambda,y},
\partial_\lambda v_{\lambda,y},
\partial_{y_1}v_{\lambda,y},\ldots,
\partial_{y_N}v_{\lambda,y}
\bigr\}.
\]
Since $0\in\mathcal M$, we have
$\dist_H(u,\mathcal M)\le\norm u_H$.
If equality holds, $0$ is a nearest point.
Otherwise, choose a minimizing sequence
$(c_jv_{\lambda_j,y_j})\subset\mathcal M$ such that
\[
\norm{u-c_jv_{\lambda_j,y_j}}_H
\longrightarrow
\dist_H(u,\mathcal M)<\norm u_H.
\]
The triangle inequality shows that $(c_j)$ is bounded. After passing to a subsequence, we may assume $c_j\to c$.
The identity
\[
\norm{u-c_jv_{\lambda_j,y_j}}_H^2
=
\norm u_H^2+c_j^2S^{-2}
-2c_j\langle u,v_{\lambda_j,y_j}\rangle_H
\]
shows that $c\neq0$: otherwise its right-hand side would tend to $\norm u_H^2$.

If $(\lambda_j,y_j)$ were not contained in a compact parameter set, Lemma~\ref{lem:conc-comp-1} would give a further subsequence for which
\[
\langle u,v_{\lambda_j,y_j}\rangle_H\longrightarrow0.
\]
The same identity would then imply
\[
\dist_H(u,\mathcal M)^2
=\norm u_H^2+c^2S^{-2},
\]
a contradiction. Thus a subsequence satisfies $(\lambda_j,y_j)\to(\lambda,y)$ with $\lambda>0$, and continuity of $\Theta$ yields
\[
\norm{u-cv_{\lambda,y}}_H=\dist_H(u,\mathcal M).
\]
Let $U=\Theta(c,\lambda,y)\neq0$ be a nearest point. The function
\[
(c',\lambda',y')
\longmapsto
\norm{u-\Theta(c',\lambda',y')}_H^2
\]
has a minimum at $(c,\lambda,y)$, an interior point of the parameter domain. Its derivative vanishes,
so
\[
\langle u-U,D\Theta(c,\lambda,y)[a]\rangle_H=0
\qquad\text{for every }a\in\R^{N+2}.
\]
Since the range of $D\Theta(c,\lambda,y)$ is
$T_U\mathcal M$, this proves
$u-U\perp_H T_U\mathcal M.$ \end{proof}

\subsection{Centering and concentration--compactness}\label{sec:global-new}

We use the concentration--compactness argument of Lions~\cite{Lions1985LimitI}. In our setting, only the unrestricted coordinates admit translations, so concentration near coordinate faces must be treated separately. We carry out this argument on the weighted spherical orthant and show the exclusion of concentration at points with a positive constrained coordinate. Let $c_d=d(d-2)/4$ and define
\[
 (\mathcal I f)(x,t):=\Omega(x,t)^\alpha f(\Phi(x,t)) =(2\sqrt{k})^\alpha(\mathcal Jf)(x,t).
\]
Lemma~\ref{lem:sphere-form-new} gives
\begin{equation}\label{eq:natural-conformal-new}
 \norm{\mathcal I f}_H^2=\Es(f)
 =\int_{\sphere}\bigl(|\nabla_{\mathds S}f|^2+c_df^2\bigr)
 \dd\sigma_a,
 \qquad
 \norm{\mathcal I f}_{2^*}=\norm{f}_{L^{2^*}(\sigma_a)}.
\end{equation}
Consequently,
\begin{equation}\label{eq:sphere-sobolev-new}
 S^{-2}\norm f_{L^{2^*}(\sigma_a)}^2\le\Es(f).
\end{equation}

The embedding $\mathcal W\hookrightarrow L^2(\sigma_a)$ is compact.
Indeed, the change of variables in Lemma~\ref{lem:sphere-form-new} gives
\[
 \norm{\mathcal I f}_{K_v}^2
 =\int_\Sigma v^{2^*-2}|\mathcal I f|^2\dd \mu
 =\frac1{4k}\norm{f}_{L^2(\sigma_a)}^2.
\]
If $(f_j)$ is bounded in $\mathcal W$, then $(\mathcal I f_j)$ is
bounded in $H$ by~\eqref{eq:natural-conformal-new}. Proposition~\ref{cor:compact-embed} supplies a subsequence converging
in $K_v$. Applying the displayed identity to differences proves that this subsequence is a Cauchy sequence in $L^2(\sigma_a)$, and therefore converges.

Multiplication by any smooth real-valued function $\chi$ on the sphere defines a bounded linear operator on $\mathcal W$. For smooth $f$, the spherical product rule gives
\[
\nabla_{\mathds S}(\chi f)
=
\chi\nabla_{\mathds S}f+f\nabla_{\mathds S}\chi.
\]
Consequently,
\[
\begin{aligned}
\Es(\chi f)
&\le
2\norm{\chi}_\infty^2
\int |\nabla_{\mathds S}f|^2\dd \sigma_a
+
\left(
2\norm{\nabla_{\mathds S}\chi}_\infty^2
+c_d\norm{\chi}_\infty^2
\right)
\int |f|^2\dd \sigma_a\\
&\le
\left(
2\norm{\chi}_\infty^2
+\frac{2}{c_d}\norm{\nabla_{\mathds S}\chi}_\infty^2
\right)\Es(f).
\end{aligned}
\]
By density, this operator extends continuously to $\mathcal W$. Since convergence in $\mathcal W$ implies convergence in $L^2(\sigma_a)$, the extension agrees with pointwise multiplication by $\chi$ on the $L^2$ representatives. Thus $\chi f\in\mathcal W$ for every $f\in\mathcal W$, and the spherical Sobolev inequality applies to $\chi f$:
\[
S^{-2}\norm{\chi f}_{L^{2^*}(\sigma_a)}^2
\le \Es(\chi f).
\]

This localization technique will be used in the compactness argument. After centering a normalized extremizing sequence, we show that a zero weak limit would force concentration at a single spherical point. Lemma~\ref{lem:strata-new} excludes points with a positive constrained coordinate, and the centering identities exclude
points where all constrained coordinates vanish.
The resulting nonzero weak limit, together with the Brezis--Lieb lemma and energy splitting, yields strong convergence to an extremal.

\begin{lemma}[Centering lemma]
\label{lem:center-new}
Let $u\in L^{2^*}(\mu)\setminus\{0\}$. There exist $\lambda>0$ and
$y_0\in\R^N$ such that
\begin{equation}
\label{eq:center-new}
\int_\Sigma
(\xi,\zeta)(\Phi(x,t))\,|T_{\lambda,y_0}u(x,t)|^{2^*}
\dd \mu
=\mathbf{0}\in\R^{N+1}.
\end{equation}
\end{lemma}
\begin{proof}
Define the probability measure
\[
\dd \nu(x,t)
:=
\frac{|u(x,t)|^{2^*}}{\norm u_{2^*}^{2^*}}
\dd \mu(x,t).
\]
For $y\in\R^N$ and $s>0$, consider the functional
\[
\mathcal F(y,s)
=
\int_\Sigma
\log\left(
\frac{s^2+|x-y|^2+|t|^2}
{s(1+|x|^2+|t|^2)}
\right)\dd \nu(x,t).
\]
This functional is well defined, continuous,
and attains its minimum.
Indeed, consider $r^2:=|x|^2+|t|^2$ and introduce the unit-scale inverse stereographic map
\[
\Phi_1(x,t)
=
\left(
\frac{2x}{1+r^2},
\frac{r^2-1}{1+r^2},
\frac{2t}{1+r^2}
\right).
\]
Consider
\[
\pi:\sphere \longrightarrow\R^{N+1},\qquad \pi(\xi,\zeta,\eta):=(\xi,\zeta),
\]
and let
\[
Y(x,t)
:= \pi (\Phi_1(x,t))=
\left(
\frac{2x}{1+r^2},
\frac{r^2-1}{1+r^2}
\right).
\]
Note that $|Y(x,t)|\leq1$. A direct calculation gives
\[
\log\left(\frac{s^2+|x-y|^2+|t|^2}{s(1+r^2)}\right)
=
\log\left(A+B\cdot Y(x,t)\right),
\]
where
\[
A=A(s,y):=\frac{1+s^2+|y|^2}{2s},
\qquad
B=B(s,y):=\left(-\frac ys,\frac{1-s^2-|y|^2}{2s}\right),
\qquad
A^2-|B|^2=1.
\]
Write $Y=Y(x,t)$, $A=\cosh L$ and $|B|=\sinh L$, with $L=L(y,s)\geq0$.
Then
\[
\log( A+B\cdot Y)\in [-L, L].
\]
This proves finiteness and continuity of $\mathcal F$, by dominated convergence.
For $e\in\mathds S^N\subset\R^{N+1}$ and $\delta\in(0,1)$, define the spherical cap
\[
\mathcal{C}_\delta(e)
:=
\left\{
\theta\in\sphere:
\ip{e}{\pi(\theta)}_{\R^{N+1}}>1-\delta
\right\}.
\]
Let $\widehat\nu$ be the pushforward of $\nu$  under $\Phi_1$. We claim that for every $\varepsilon>0$, there exists $\delta\in(0,1)$ such that $\sup_{e\in\mathds S^N}\widehat\nu(\mathcal{C}_\delta(e))<\varepsilon$. Suppose otherwise. Then there exist $\varepsilon_0>0$, a sequence $\delta_j\to 0^{+}$, and vectors $e_j\in\mathds S^N$ such that
\[
\widehat\nu(\mathcal{C}_{\delta_j}(e_j))\ge\varepsilon_0,
\qquad\text{for every }j.
\]
After passing to a subsequence, we may assume that $e_j\to e\in\mathds S^N$. Fix $\tau\in(0,1)$. Since $|\pi(\theta)|\le1$, for every $\theta\in \mathcal{C}_{\delta_j}(e_j)$,
\[
\begin{aligned}
\langle e,\pi(\theta)\rangle
=\langle e_j,\pi(\theta)\rangle
+\langle e-e_j,\pi(\theta)\rangle
>1-\delta_j-|e-e_j|>1-\tau,
\end{aligned}
\]
for all sufficiently large $j$. Therefore, $\mathcal{C}_{\delta_j}(e_j)\subset \mathcal{C}_\tau(e)$, and consequently $\widehat\nu(\mathcal{C}_\tau(e))\ge\varepsilon_0$.
Letting $\tau\to 0^{+}$ and using continuity from above, we obtain
\[
\widehat\nu\left(
\left\{
\theta\in\sphere:
\ip{e}{\pi(\theta)}_{\R^{N+1}} =1
\right\}
\right)\ge\varepsilon_0>0.
\]
The preceding set is the singleton $\{(e,0)\}$,
which lies outside $\Phi_1(\Sigma)$ and therefore
has $\widehat\nu$-measure zero, a contradiction.

Fix $\varepsilon\in(0,1/2)$ and choose the corresponding
$\delta\in(0,1)$. Consider $L\ge1$ so that $|B|=\sinh L>0$. Set
\[
e:=-\frac{B}{|B|}\in \mathds S^N.
\]
Whenever $\Phi_1(x,t)\notin \mathcal{C}_\delta(e)$, we have $e\cdot Y(x,t)\le1-\delta$. It follows that
\[
\begin{aligned}
A+B\cdot Y(x,t)
&=\cosh L-\sinh L\,e\cdot Y(x,t)\\
&\ge\cosh L-(1-\delta)\sinh L\\
&\ge K_\delta e^L,
\end{aligned}
\]
where $K_\delta := \frac \delta2(1-e^{-2})$. Let $m_L:=\nu(\Phi_1^{-1}(\mathcal{C}_\delta(e)))
=\widehat\nu(\mathcal{C}_\delta(e))<\varepsilon$. The logarithm defining $\mathcal F$ is bounded below by $L+\log K_\delta$ on $\Sigma\setminus \Phi_1^{-1}(\mathcal{C}_\delta(e))$ and by
$-L$ on $\Phi_1^{-1}(\mathcal{C}_\delta(e))$. Therefore,
\[
\begin{aligned}
\mathcal F(y,s)
&\ge
(1-m_L)(L+\log K_\delta)-m_LL\\
&=(1-2m_L)L+(1-m_L)\log K_\delta\\
&\ge
(1-2\varepsilon)L+\log K_\delta,
\end{aligned}
\]
because $m_L<\varepsilon$ and $\log K_\delta<0$.
Since $\varepsilon<1/2$ and $A=\cosh L$, it follows that
\[
\mathcal F(y,s)\longrightarrow+\infty
\qquad\text{whenever }A\longrightarrow+\infty.
\]
For every $A_0\ge1$, the set $\{(y,s):A\le A_0\}$ is compact in $\R^N\times(0,\infty)$, because it is closed and
\[
\frac1{2A_0}\le s\le2A_0,
\qquad
|y|^2\le2A_0s\le4A_0^2.
\]
The lower bound confines each sublevel set of $\mathcal F$ to a compact set of the form $\{A\le A_0\}$. Continuity makes that sublevel set closed. Thus $\mathcal F$ attains its minimum at some $(y_*,s_*)\in\R^N\times(0,\infty)$.
For $s\ge s_*/2$ write $D_{y,s}(x,t)=s^2+|x-y|^2+|t|^2$.
Differentiation under the integral is justified locally in parameters by the bounds
\[
\left|\frac{2(x_i-y_i)}{D_{y,s}}\right|\leq\frac{1}{s}\leq\frac{2}{s_*},
\qquad
\left|\frac{2s}{D_{y,s}}-\frac{1}{s}\right|\leq\frac{1}{s}\leq\frac{2}{s_*}.
\]
The vanishing derivatives at the minimizer imply
\begin{equation}\label{eq:zero-mean}
  \int_\Sigma\frac{2s_*(x-y_*)}{D_{y_*,s_*}}\dd \nu=0,
\qquad
\int_\Sigma
\frac{|x-y_*|^2+|t|^2-s_*^2}{D_{y_*,s_*}}\dd \nu=0.  
\end{equation}
Let $\Psi(x,t)=\frac{\sqrt{k}}{s_*}(x-y_*,t)$. Then
\[
(\xi,\zeta)(\Phi(\Psi(x,t)))
=
\left(
\frac{2s_*(x-y_*)}{D_{y_*,s_*}},
\frac{|x-y_*|^2+|t|^2-s_*^2}{D_{y_*,s_*}}
\right).
\]
Thus the identities~\eqref{eq:zero-mean} give zero mean for the unrestricted spherical coordinates with respect to $\Psi_\#\nu$. Set
\[
\lambda=\frac{s_*}{\sqrt{k}},
\qquad
y_0=-\frac{y_*\sqrt{k}}{s_*},
\]
and let $g=T_{\lambda,y_0}u$.
The change of variables gives
\[
\norm{g}_{2^*}=\norm u_{2^*},
\qquad
\frac{|g(x,t)|^{2^*}}{\norm{g}_{2^*}^{2^*}}\dd \mu
=
\Psi_\#\nu.
\]
The zero-mean identities~\eqref{eq:zero-mean} yield~\eqref{eq:center-new}.
\end{proof}

\begin{lemma}\label{lem:single-atom-new}
Suppose $f_j\rightharpoonup0$ in $\mathcal W$, $\norm{f_j}_{L^{2^*}(\sigma_a)}=1$, and $\Es(f_j)\to S^{-2}$. Then a subsequence satisfies
\[
 |f_j|^{2^*}\dd\sigma_a\stackrel{*}{\rightharpoonup}\delta_P
\]
for a point $P\in\sphere$.
\end{lemma}
\begin{proof}
The compact embedding $\mathcal W\hookrightarrow L^2(\sigma_a)$ implies that $f_j\to0$ strongly in $L^2(\sigma_a)$. Consider the following nonnegative Radon measures:
\[
\nu_j := |f_j|^{2^*}\dd\sigma_a,\qquad \kappa_j:= |\nabla_{\mathds S}f_j|^2\dd\sigma_a.
\]
Since the spherical orthant is a compact metric space and the total masses of $\nu_j$ and $\kappa_j$ are uniformly bounded, along a common subsequence, the measures converge in the weak-* topology to finite nonnegative Radon measures $\nu$ and $\kappa$, respectively.
Testing against the constant function $\mathbf{1}$ gives
\begin{equation}\label{eq:limit-meas}  \nu(\sphere)=1, \qquad \kappa(\sphere)=S^{-2}.  
\end{equation}
Fix $\chi\in C^\infty(\sphere)$. By the localization argument,
\[
\Es(\chi f_j)
=
\int_{\sphere}\chi^2|\nabla_{\mathds S}f_j|^2
\dd\sigma_a+o(1).
\]
Applying the spherical Sobolev inequality to $\chi f_j$
and passing to the weak-* limits gives
\begin{equation}\label{eq:sharp-smooth}
S^{-2}
\left(\int_{\sphere}|\chi|^{2^*}\dd\nu\right)^{2/2^*}
\leq
\int_{\sphere}\chi^2\dd\kappa.
\end{equation}
Uniform approximation by smooth functions extends this inequality to every real-valued $\chi\in C(\sphere)$.

Consider the measure $\mathrm m:=\nu+\kappa$ and fix a Borel set $E\subset \sphere$. Choose a compact set $K_\ell$ and a relatively open set $O_\ell$ such that
\[
K_\ell\subset E\subset O_\ell,
\qquad
\mathrm m(O_\ell\setminus K_\ell)<\frac1\ell, \qquad \ell\ge1,
\]
and choose $g_\ell\in C(\sphere)$ satisfying
\[
0\le g_\ell\le1,
\qquad
g_\ell=1\ \text{on }K_\ell,
\qquad
g_\ell=0\ \text{on }\sphere \setminus O_\ell.
\]
Consequently,
\[
\int_{\sphere}|g_\ell-\mathbf1_E|\dd \mathrm m
\le \mathrm m (O_\ell\setminus K_\ell)<\frac1\ell.
\]

Restrictions to $\sphere$ of real polynomials on $\R^{n+1}$ form an algebra containing the constants
and separating points. By the Stone--Weierstrass theorem,
they are uniformly dense in $C(\sphere)$. Choose such restrictions $\chi_\ell$ with
\[
\norm{\chi_\ell-g_\ell}_{L^\infty(\sphere)}<\frac1\ell.
\]
Each $\chi_\ell$ satisfies
\[
|\chi_\ell|\le 1+\frac1\ell\le2,
\qquad
\int_{\sphere}|\chi_\ell-\mathbf1_E|\dd \mathrm m
\le\frac{\mathrm m(\sphere)+1}{\ell}\longrightarrow0.
\]
Since $\nu\le \mathrm m$, $\kappa\le \mathrm m$, and
$|\mathbf1_E|^{2^*}=\mathbf1_E$, we obtain
\[
\begin{aligned}
\left|\int_{\sphere}|\chi_\ell|^{2^*}\dd\nu-\nu(E)\right|
&\le
2^*\,2^{2^*-1}
\int_{\sphere}|\chi_\ell-\mathbf1_E|\dd \mathrm m
\longrightarrow0,\\
\left|\int_{\sphere}\chi_\ell^2\dd \kappa-\kappa(E)\right|
&\le
4\int_{\sphere}|\chi_\ell-\mathbf1_E|\dd \mathrm m
\longrightarrow0.
\end{aligned}
\]
Applying inequality~\eqref{eq:sharp-smooth} to $\chi_\ell$ and letting $\ell\to\infty$ yields
\[
S^{-2}\nu(E)^{2/2^*}\le\kappa(E)
\qquad\text{for every Borel set }E\subset \sphere.
\]
Therefore,
\[
 \nu(E)^{2/{2^*}}+(1-\nu(E))^{2/{2^*}}=\nu(E)^{2/{2^*}}+\nu(\sphere \setminus E)^{2/{2^*}}\le S^2(\kappa(E)+\kappa(\sphere \setminus E))=1.
\]
Since $2/{2^*}<1$, we conclude that $\nu(E)\in\{0,1\}$. Therefore, $\nu$ is a Dirac measure. 
\end{proof}

\subsection{Exclusion of concentration away from the common face}\label{sec:excl-conc.}

\begin{lemma}[Admissibility Lemma]
\label{lem:face-sobolev-admissibility}
For $J\subset\{1,\ldots,M\}$, let $\Sigma_J:=\{(x,t)\in\R^{n}:t_\ell>0 \text{ for every }\ell\in J\}$, and define
\[
w_J:=\prod_{\ell\in J}t_\ell^{a_\ell},\qquad
\dd\mu_J := w_J\dd x\dd t,
\qquad
D_J:=N+M+\sum_{\ell\in J}a_\ell.
\]
For $1<p<D_J$, set $p_J^*:=pD_J/(D_J-p)$.
Suppose that $f\in W_{\mathrm{loc}}^{1,1}(\Sigma_J)$,
$\nabla f\in L^p(\Sigma_J,\mu_J)$, and $\mu_J(\{|f|>s\})<\infty$ for every $s>0$. Then $f\in L^{p_J^*}(\Sigma_J,\mu_J)$ and
\[
\norm{f}_{L^{p_J^*}(\mu_J)}
\leq
S_{J,p}\norm{\nabla f}_{L^p(\mu_J)},
\]
where $S_{J,p}$ is the sharp Sobolev constant.
\end{lemma}

\begin{proof}
If $J\ne\varnothing$, permuting coordinates identifies
$\Sigma_J$ with
$\R^{N+M-|J|}\times(0,\infty)^{|J|}$.
The hypotheses place $f$ in the homogeneous space defined in Section~4 of \cite{Nguyen2015}.
Proposition~4.1(i) of that reference applies with
\[
n=N+M,\qquad m=|J|,\qquad
n_a=D_J,
\]
the exponents $(a_\ell)_{\ell\in J}$, and the Euclidean
norm.
If $J=\varnothing$, it suffices to use the classical whole-space Sobolev inequality.
\end{proof}

\begin{lemma}
\label{lem:strata-new}
Let $(f_i)\subset\mathcal W$ satisfy
\[
f_i\rightharpoonup0\quad\text{in }\mathcal W,
\qquad
\norm{f_i}_{L^{2^*}(\sigma_a)}=1,
\qquad
\Es(f_i)\longrightarrow S^{-2}.
\]
Suppose that, along a subsequence,
\[
|f_i|^{2^*}\dd \sigma_a
\stackrel{*}{\rightharpoonup}\delta_P,
\qquad\text{for some }P\in\sphere.
\]
Then
\[
\eta_1(P)=\cdots=\eta_M(P)=0.
\]
\end{lemma}

\begin{proof}
Suppose, to the contrary, that $\eta_j(P)>0$ for some
$j\in\{1,\ldots,M\}$. Choose a smooth spherical function $\chi$ with $0\leq\chi\leq1$, equal to one near $P$, whose support is contained in $\{\eta_j>0\}$ and avoids $P_+$.
Consider the conformal isometry
\[
(\mathcal I f)(x,t)
=
\Omega(x,t)^{\alpha}f(\Phi(x,t)),
\]
and set
\[
h_i=\mathcal I(\chi f_i).
\]
Then there exist $R>0$ and $0<\tau_0<\tau_1<\infty$, independent of $i$, such that each $h_i$ vanishes almost everywhere outside
\[
K:=\{(x,t)\in\Sigma:
      |(x,t)|\leq R,\ \tau_0\leq t_j\leq\tau_1\}.
\]
The set $K$ is bounded and stays away from $\{t_j=0\}$, but it may approach the other coordinate faces.
The concentration assumption and the $L^{2^*}$ isometry give
\begin{equation}\label{eq:conv-hi}
  \norm{h_i}_{2^*}^{2^*}
=
\int_{\sphere}|\chi|^{2^*}|f_i|^{2^*}\dd \sigma_a
\longrightarrow1.  
\end{equation}
Expanding the localized energy yields
\[
\norm{h_i}_H^2
=\Es(\chi f_i)
=
\int_{\sphere}\chi^2
|\nabla_{\mathds S}f_i|^2\dd \sigma_a
+o(1)
\leq\Es(f_i)+o(1),
\]
because $f_i\to0$ in $L^2(\sigma_a)$.
Consequently,
\begin{equation}
\label{eq:localized-mass-energy-new}
\limsup_{i\to\infty}\norm{h_i}_H^2\leq S^{-2}.
\end{equation}
Moreover,
\[
\norm{h_i}_{L^2(\mu)}^2 = \int_{\Sigma} \Omega^{2\alpha}|(\chi f_i)\circ \Phi|^2 \dd \mu
=
\int_{\sphere}
\bigl(\Omega^{2\alpha -d}\circ\Phi^{-1}\bigr)
|\chi f_i|^2\dd \sigma_a
\longrightarrow0,
\]
because $\Omega^{-2}\circ\Phi^{-1}$ is bounded on $\supp\chi$.

Set
\[
 \Sigma'=\{(x,t)\in\R^{n}:t_\ell>0\text{ for }\ell\ne j\},
 \qquad w'=\prod_{\ell\ne j}t_\ell^{a_\ell},
 \qquad \dd\mu'=w'\dd x\dd t.
\]
Its effective dimension is $D=N+M+\sum_{\ell\ne j}a_\ell=d-a_j$.
At this point, we identify each $h_i$ with its zero extension to $\Sigma'$. 
Since $\mu'(K)<\infty$, we have $\mu'(\{|h_i|>s\})<\infty$. Because $h_i$ vanishes near $\{t_j=0\}$, it belongs to $W_{\mathrm{loc}}^{1,2}(\Sigma')$, with gradient equal to the zero extension of $\nabla h_i$. Indeed, on $K$, $\tau_0^{a_j}w'\leq w\leq\tau_1^{a_j}w'$. Consequently,
\[
\norm{h_i}_{L^2(\mu')}^2
\leq\tau_0^{-a_j}\norm{h_i}_{L^2(\mu)}^2\longrightarrow0,
\qquad
\norm{\nabla h_i}_{L^2(\mu')}^2
\leq\tau_0^{-a_j}\norm{h_i}_H^2.
\]
Apply Lemma~\ref{lem:face-sobolev-admissibility} with $J=\{1,\ldots,M\}\setminus\{j\}$, so that
$\Sigma'=\Sigma_J$, $\mu'=\mu_J$, and $D=D_J$.

Suppose that $a_j>0$. If $D>2$, Lemma~\ref{lem:face-sobolev-admissibility} with $p=2$ gives
\[
\sup_i\norm{h_i}_{L^Q(\mu')}<\infty,
\]
for $Q=2D/(D-2) > 2^*$. If $D=2$, choose $d/(d-1)<p<2$. Since $\mu'(K)<\infty$,
\[
\norm{\nabla h_i}_{L^{p}(\mu')}
\leq
\mu'(K)^{1/p-1/2}\norm{\nabla h_i}_{L^2(\mu')}.
\]
Lemma~\ref{lem:face-sobolev-admissibility} gives a uniform $L^Q(\mu')$ bound with $Q=2p/(2-p)>2^*$.

In either case, choose $\vartheta\in(0,1)$ such that
\[
\frac1{2^*}=\frac{\vartheta}{2}+\frac{1-\vartheta}{Q}.
\]
Interpolation yields
\[
\norm{h_i}_{L^{2^*}(\mu')}
\leq
\norm{h_i}_{L^2(\mu')}^\vartheta
\norm{h_i}_{L^Q(\mu')}^{1-\vartheta}
\longrightarrow0.
\]
Consequently,
\[
\norm{h_i}_{L^{2^*}(\mu)}^{2^*}
\leq
\tau_1^{a_j}\norm{h_i}_{L^{2^*}(\mu')}^{2^*}
\longrightarrow0,
\]
contrary to~\eqref{eq:conv-hi}.

Consider now the case $a_j=0$. Then $D=d$ and $w'=w$
on $\Sigma$. Reflection across $\{t_j=0\}$ gives
\[
I_{w'}
:=
\int_{\Sigma'\cap\{|(x,t)|<1\}}w'\dd x\dd t
=
2I_w.
\]
Let $S'$ be the sharp Sobolev constant on $(\Sigma',\mu')$. When $M=1$ and $a_1=0$, we have $\Sigma'=\R^n$ and $w'\equiv1$ by the empty product convention, so $S'$ is the classical whole-space constant and $I_{w'}$ is the volume of the full unit ball. In either case, formula~\eqref{eq:normalization-ledger} gives
\[
\frac{S'}{S} = \left(\frac{I_{w'}}{I_w}\right)^{-1/d} = 2^{-1/d}.
\]
Applying the sharp inequality on $\Sigma'$ to the zero extensions gives
\[
\begin{aligned}
\norm{h_i}_H^2
&=\int_{\Sigma}|\nabla h_i|^2\dd\mu\\
&=\int_{\Sigma'}|\nabla h_i|^2\dd\mu'\\
&\geq (S')^{-2}\norm{h_i}_{L^{2^*}(\mu')}^2\\
&=2^{2/d}S^{-2}\norm{h_i}_{L^{2^*}(\mu)}^2.
\end{aligned}
\]
Passing to the limit using
\eqref{eq:localized-mass-energy-new} gives
\[
S^{-2}\geq2^{2/d}S^{-2},
\]
a contradiction. Thus no constrained coordinate of $P$ is positive.
\end{proof}

\subsection{Strong convergence to an extremal}\label{sec:strong-conv}

\begin{proposition}\label{prop:nonvanishing-new}
Let $(u_j)\subset H$ be a sequence satisfying
\[
\norm{u_j}_H=1,
\qquad
\norm{u_j}_{2^*}\longrightarrow S.
\]
Then there exist a subsequence, still denoted by $(u_j)$, sequences $(\lambda_j)\subset (0,\infty)$ and $(y_j)\subset\R^N$, and a function $u\in H\setminus\{0\}$ such that
\[
g_j(x,t)
:=
\lambda_j^{(d-2)/2}
u_j\bigl(\lambda_j(x-y_j),\lambda_j t\bigr)
\rightharpoonup u
\quad\text{in }H.
\]
\end{proposition}
\begin{proof}
Apply the centering technique of Lemma~\ref{lem:center-new} to each $u_j$ and write $g_j=T_{\lambda_j,y_j}u_j$. Then $\norm{g_j}_H=1$, $\norm{g_j}_{2^*}\to S$, and the unrestricted spherical moments vanish. Since $(g_j)$ is bounded in $H$, pass to a subsequence such that $g_j\rightharpoonup u$ in $H$.
Suppose that $u=0$ and set
\[
f_j=\mathcal I^{-1}\bigl(g_j/\norm{g_j}_{2^*}\bigr).
\]
Since $\mathcal I:\mathcal W\to H$ is an isometric isomorphism and $\norm{g_j}_{2^*}\to S>0$,
\[
f_j\rightharpoonup0\quad\text{in }\mathcal W,
\qquad
\norm{f_j}_{L^{2^*}(\sigma_a)}=1,
\qquad
\Es(f_j)\longrightarrow S^{-2}.
\]
The centering identity~\eqref{eq:center-new}, expressed in spherical coordinates, reads
\[
\int_{\sphere}(\xi,\zeta)|f_j|^{2^*}\dd\sigma_a=0.
\]
By Lemma~\ref{lem:single-atom-new}, after further extraction,
\[
|f_j|^{2^*}\dd\sigma_a
\stackrel{*}{\rightharpoonup}\delta_P.
\]
Passing to the limit in the centering identity gives
$\xi(P)=0$ and $\zeta(P)=0$.
Lemma~\ref{lem:strata-new} also gives $\eta(P)=0$,
contradicting $P\in\sphere$. Thus $u\neq0$.
\end{proof}

\begin{lemma}\label{lem:strong-new}
Let $(u_j)\subset H$ satisfy
\[
\norm{u_j}_H=1,
\qquad
\norm{u_j}_{2^*}\longrightarrow S,
\qquad
u_j\rightharpoonup u\ne0
\quad\text{in }H.
\]
Then a subsequence converges strongly in $H$ to $u$,
and $u\in\mathcal M$ with $\norm u_H=1$.
\end{lemma}
\begin{proof}
Fix a positive normalized bubble $v$. By Proposition~\ref{cor:compact-embed}, after passing to a subsequence, $u_j\to u$ strongly in $K_v$. Up to a further subsequence, $u_j$ converges to $u$ almost everywhere with respect to $v^{2^*-2}\dd\mu$, and hence $\mu$-almost everywhere, because $v>0$ on $\Sigma$.
Set $b_j:=u_j-u$. Weak convergence in $H$ gives
\begin{equation}\label{eq:compactness-energy-splitting}
1=\norm{u}_H^2+\norm{b_j}_H^2+o(1).
\end{equation}
By the Brezis--Lieb lemma~\cite{BrezisLieb1983}
and $\norm{u_j}_{2^*}\to S$,
\begin{equation}\label{eq:compactness-mass-splitting}
S^{2^*}=\norm{u}_{2^*}^{2^*}+\norm{b_j}_{2^*}^{2^*}+o(1).
\end{equation}
Applying the Sobolev inequality to $u$ and $b_j$ and using~\eqref{eq:compactness-energy-splitting}--\eqref{eq:compactness-mass-splitting}, we obtain
\[
1\geq S^{-2}\lim_{j\to\infty}
\bigl(\norm{u}_{2^*}^2+\norm{b_j}_{2^*}^2\bigr)=\theta^{2/2^*}+(1-\theta)^{2/2^*},
\]
where $\theta = \norm u_{2^*}^{2^*}/S^{2^*} \in (0,1]$. Because $2/2^*<1$, the right-hand side is strictly greater than $1$ when $0<\theta<1$. Hence $\theta=1$, so $\norm{u}_{2^*}=S$.

The Sobolev inequality and
\eqref{eq:compactness-energy-splitting} now give
\[
1=S^{-2}\norm{u}_{2^*}^2\leq\norm{u}_H^2\leq1.
\]
Thus $\norm{u}_H=1$, and
\eqref{eq:compactness-energy-splitting} yields
$\norm{u_j-u}_H\to0$.
The equality classification in
\cite[Proposition~4.1]{Nguyen2015}, applicable to the homogeneous class identified in the Introduction,
gives $u\in\mathcal M$.
\end{proof}

\begin{proof}[Proof of Theorem~\ref{thm:compact-main}]
Apply Proposition~\ref{prop:nonvanishing-new} and then Lemma~\ref{lem:strong-new} to the transformed sequence. Every transformation used is of the form in Lemma~\ref{lem:symmetry-new}.
\end{proof}

\section{Local and global stability estimates}
\label{sec:proofs}

\subsection{Local stability}
\begin{proof}[Proof of Theorem~\ref{thm:local-stability}]
We may assume
\begin{equation}\label{eq:dist-less}
    0<\dist_H(u,\mathcal M)\le\varepsilon_b\norm u_H<\norm u_H,
\end{equation}
where $\varepsilon_b\in(0,1)$ will be chosen below. By Proposition~\ref{prop:dist-attainment}, choose a nearest extremal $cv_{\lambda,y}\in\mathcal M$. Condition~\eqref{eq:dist-less} implies $c\ne0$, and
\[
u=cv_{\lambda,y}+h,
\qquad
\norm h_H=\dist_H(u,\mathcal M),
\qquad
h\perp_H T_{cv_{\lambda,y}}\mathcal M.
\]
Then $\norm{u}_H^2=S^{-2}c^2+\norm{h}_H^2$. Let $g:=c^{-1}T_{\lambda,y}^{-1}h$ and write
\[
u=c\,T_{\lambda,y}(v+g),
\qquad
g\perp_HT_{v}\mathcal M,
\]
where $v$ is the normalized bubble in~\eqref{eq:extrema-func}.
Note that
\begin{equation}\label{eq:relative-smallness-new}
s:=\norm{g}_H
=\frac{\norm h_H}{|c|}
=\frac{\norm h_H}
       {S\sqrt{\norm u_H^2-\norm h_H^2}}
\le
\frac{\varepsilon_b}{S\sqrt{1-\varepsilon_b^2}}.
\end{equation}
Apply Proposition~\ref{prop:variations-new} to $F(f)=\norm{f}_{2^*}^2$ at $v$ in the direction $g$, and set
\[
A=\int_\Sigma v^{2^*} \dd \mu=1,\qquad B=\int_\Sigma v^{2^*-1}g \dd \mu
=S^2\langle v,g\rangle_H=0,
\qquad
C=\int_\Sigma v^{2^*-2}g^2 \dd \mu.
\]
Taylor's formula gives
\[
F(v+g)=1+(2^*-1)C+R(g),
\qquad
|R(g)|\leq\varepsilon_{\mathrm{rem}}(s)s^2,
\]
where $\varepsilon_{\mathrm{rem}}(s) \longrightarrow0$ as $s \longrightarrow 0$. Continuity of $D^2F$ at $v$ makes this bound $o(\norm{g}_H^2)$ uniformly over all directions $g\in H$. Using $\ip{v}{g}_H=0$ and $\norm v_H^2=S^{-2}$, we obtain
\[
\delta(v+g) = \norm v^2_H+2\langle v,g\rangle_H+\norm g^2_H - S^{-2}F(v+g)
=
s^2-(2^*-1)S^{-2}C-S^{-2}R(g).
\]
Corollary~\ref{cor:gap-new} gives
\[
s^2-(2^*-1)S^{-2}C
\ge \frac{4}{d+4}s^2.
\]
Using the remainder estimate, we therefore obtain
\[
\begin{aligned}
\delta(v+g)
&=s^2-(2^*-1)S^{-2}C-S^{-2}R(g)\\
&\ge \frac{4}{d+4}s^2-S^{-2}|R(g)|\\
&\ge
\left(\frac{4}{d+4}
      -S^{-2}\varepsilon_{\mathrm{rem}}(s)\right)s^2.
\end{aligned}
\]
Fix $b\in(0,4/(d+4))$. Since
$\varepsilon_{\mathrm{rem}}(s)\to0$ as $s\to 0^{+}$,
there exists $s_b>0$ such that
\[
S^{-2}\varepsilon_{\mathrm{rem}}(s)
\le \frac{4}{d+4}-b
\qquad\text{for every }0<s\le s_b.
\]
Consequently,
\[
\delta(v+g)\ge bs^2
\qquad\text{whenever }0<s\le s_b.
\]
By equation~\eqref{eq:relative-smallness-new}, the assumption
$\dist_H(u,\mathcal M)\le\varepsilon_b\norm u_H$, with
$\varepsilon_b<1$, gives
\[
s\le\frac{\varepsilon_b}{S\sqrt{1-\varepsilon_b^2}}.
\]
Choose $\varepsilon_b\in(0,1)$ sufficiently small that
\[
\frac{\varepsilon_b}{S\sqrt{1-\varepsilon_b^2}}
\le s_b.
\]
It follows that $\delta(v+g)\ge bs^2$.

Finally, $T_{\lambda,y}$ preserves both the $H$ norm
and the $L^{2^*}(\mu)$ norm, while multiplication by
$c$ multiplies their squares by $c^2$. Since
$u=cT_{\lambda,y}(v+g)$, we obtain
\[
\delta(u)
=c^2\delta(v+g)
\ge bc^2s^2
=b\norm h_H^2
=b\,\dist_H(u,\mathcal M)^2.
\]
The choices of $s_b$ and $\varepsilon_b$ depend only
on $b$ and the fixed parameters of the inequality,
because the Taylor expansion is taken at the fixed
normalized bubble $v$.
\end{proof}

\subsection{Global stability}
\begin{proof}[Proof of Theorem~\ref{thm:global-stability}]
Suppose that the asserted estimate fails. Then there exists a sequence $(u_j)\subset H$ such that $\dist_H(u_j,\mathcal M)>0$ and
\[
\frac{\delta(u_j)}
     {\dist_H(u_j,\mathcal M)^2}\longrightarrow0.
     \]
We may assume $\norm{u_j}_H=1$. Thus,
$\delta(u_j)\to0$ and $\norm{u_j}_{2^*}\to S$.
Theorem~\ref{thm:compact-main} gives, after passing to a subsequence and applying the allowed symmetries, strong convergence in $H$ to an element of $\mathcal M$, i.e. $\dist_H(u_j,\mathcal M) \longrightarrow0$. Fix $b\in(0,4/(d+4))$. Theorem~\ref{thm:local-stability} gives $\varepsilon_b\in(0,1)$ such that 
\[
\dist_H(u_j,\mathcal M)\le\varepsilon_b \implies \delta(u_j)\ge b\,\dist_H(u_j,\mathcal M)^2. 
\]
For all sufficiently large $j$, $\dist_H(u_j,\M)\le\varepsilon_b$, which contradicts the assumed quotient limit.
\end{proof}

\subsection{Strict inequality for the optimal stability constant}
\label{subsec:strict-stability-constant}

\begin{proof}[Proof of Theorem~\ref{thm:strict-stability-constant}]
Let
\[
    R^2=|\xi|^2+\zeta^2+|\eta|^2
\]
and define
\[
    P(\xi,\zeta,\eta)
    :=\xi_1^2-\frac{R^2}{d+1}.
\]
Since $\mathscr D(\xi_1^2)=2$ and
$\mathscr D(R^2)=2(d+1)$, we have
$\mathscr DP=0$.
Thus, by the definition in Lemma~\ref{lem:polynomial-new},
$P\in\mathscr H_2$, and its restriction
\[
    p:=P|_{\sphere}
    =\xi_1^2-\frac{1}{d+1}
\]
belongs to $\mathcal Y_2$. Taking $g=1$ and $g=p^2$ in~\eqref{eq:spherical-weak-new}, respectively, gives
\[
\int_{\sphere}p\dd\sigma_a=0,\qquad (d+1)\int_{\sphere}p^3\dd\sigma_a=\int_{\sphere}p|\nabla_{\mathds S}p|^2\dd\sigma_a.
\]
Since $\nabla_{\mathds S}p=2\xi_1(e_1-\xi_1\theta)$, where $\theta=(\xi,\zeta,\eta)\in\sphere$ and $e_1$ is the first coordinate vector, we have
\[
|\nabla_{\mathds S}p|^2=4\xi_1^2(1-\xi_1^2) =4\left(p+\frac1{d+1}\right)\left(\frac{d}{d+1}-p\right),
\]
and
\begin{equation}\label{eq:third-moment-identity}
    \int_{\sphere}p^3\dd\sigma_a
    =
    \frac{4(d-1)}{(d+1)(d+5)}
    \int_{\sphere}p^2\dd\sigma_a
    >0.
\end{equation}
Set
\[
h:=v(p\circ\Phi),\qquad u_s:=v+sh.
\]
By Theorem~\ref{thm:spectral-decomp} and~\eqref{eq:tangent-space},
\[
\mathcal L_vh=\Gamma_2h,
\qquad T_v\mathcal M=E_1\oplus E_2.
\]
Since distinct eigenspaces of $\mathcal L_v$ are orthogonal
in $K_v$, for every $e\in T_v\mathcal M$ we have
\[
    \langle h,e\rangle_H
    =(\mathcal L_vh,e)_{K_v}
    =\Gamma_2(h,e)_{K_v}=0.
\]
Hence, $h\perp_H T_v\mathcal M$. The equality characterization in Corollary~\ref{cor:gap-new} therefore gives
\begin{equation}\label{eq:quadratic-endpoint}
\norm h_H^2-(2^*-1)S^{-2}\int_\Sigma v^{2^*-2}h^2\dd\mu=\frac4{d+4}\norm h_H^2,
\end{equation}
and by the conformal change of variables
\begin{equation}\label{eq:positive-third-moment} 
\int_\Sigma v^{2^*-3}h^3\dd\mu =(2\sqrt{k})^{-d} \int_{\sphere}p^3\dd\sigma_a>0.
\end{equation}
By Proposition~\ref{prop:dist-attainment}, choose a nearest point $U_s\in\mathcal M$ to $u_s$. Since
\[
\norm{U_s-v}_H
\leq\norm{U_s-u_s}_H+\norm{u_s-v}_H
\leq2|s|\norm h_H,
\]
we have $U_s\to v$ in $H$. For sufficiently small $|s|$, write $U_s=\Theta(z_s)$, where $z_s=(c_s,\lambda_s,y_s)$. Since $\Theta$ is an embedding, $z_s\to z_0:=(1,1,0)$ as $s\to0$. Taylor's formula gives
\[
U_s-v=\Theta(z_s) - \Theta(z_0)=D\Theta(z_0)[z_s-z_0]+O(|z_s-z_0|^2)
\quad\text{in }H.
\]
The injectivity of $D\Theta(z_0)$ implies
$|z_s-z_0|\leq C\norm{U_s-v}_H$.
Since $h\perp_H T_v\mathcal M$, it follows that
\[
|\langle h,U_s-v\rangle_H|
\leq C|z_s-z_0|^2
\leq C\norm{U_s-v}_H^2.
\]
By the minimality of $U_s$,
\[
\begin{aligned}
    s^2\norm{h}_H^2
    &\geq \norm{u_s-U_s}_H^2\\
    &=s^2\norm{h}_H^2+\|U_s-v\|_H^2
    -2s\langle h,U_s-v\rangle_H\\
    &\geq s^2\norm{h}_H^2
    +(1-2C|s|)\|U_s-v\|_H^2.
\end{aligned}
\]
Thus, $U_s=v$ for sufficiently small $|s|$, and
\begin{equation}\label{eq:exact-distance}
    \dist_H(u_s,\mathcal M)^2
    =s^2\norm{h}_H^2.
\end{equation}

Since $h=v(p\circ\Phi)$ and $p$ is bounded,
we have
\[
    \frac12\leq 1+s(p\circ\Phi)\leq\frac32
\]
for sufficiently small $|s|$.
Hence, the third-order Taylor expansion of
$t\mapsto t^{2^*}$ on this interval has a
uniform remainder of order $O(s^4)$.
Using
\[
    \int_\Sigma v^{2^*}\dd \mu=1
    \qquad\text{and}\qquad
    \int_\Sigma v^{2^*-1}h\dd \mu=0,
\]
and expanding the resulting integral to the
power $2/2^*$, we obtain
\[
\begin{aligned}
\norm{u_s}_{2^*}^2
&=1+(2^*-1)s^2\int_\Sigma v^{2^*-2}h^2\dd\mu\\
&\quad+\frac{(2^*-1)(2^*-2)}3s^3
\int_\Sigma v^{2^*-3}h^3\dd\mu+O(s^4).
\end{aligned}
\]
Using $\norm{u_s}_H^2=S^{-2}+s^2\norm h_H^2$, together with~\eqref{eq:quadratic-endpoint} and~\eqref{eq:exact-distance}, we obtain
\[
\frac{\delta(u_s)}{\dist_H(u_s,\mathcal M)^2}=\frac4{d+4}-s\frac{(2^*-1)(2^*-2)S^{-2}}{3\norm h_H^2} \int_\Sigma v^{2^*-3}h^3\dd\mu+O(s^2).
\]
Since $\mathcal L_v h=\Gamma_2 h$, the conformal change of
variables gives
\[
    \norm{h}_H^2
    =\Gamma_2\int_\Sigma v^{2^*-2}h^2\dd \mu
    =\Gamma_2(2\sqrt{k})^{-d}
    \int_{\sphere}p^2\dd\sigma_a.
\]
Combining this identity with
\eqref{eq:third-moment-identity} and
\eqref{eq:positive-third-moment}, we obtain
\[
    \frac{\displaystyle
    \int_\Sigma v^{2^*-3}h^3\dd \mu}
    {\norm{h}_H^2}
    =
    \frac{1}{\Gamma_2}
    \frac{\displaystyle
    \int_{\sphere}p^3\dd\sigma_a}
    {\displaystyle
    \int_{\sphere}p^2\dd\sigma_a}
    =
    \frac{4(d-1)}
    {\Gamma_2(d+1)(d+5)}.
\]
Recalling that
\[
    S^{-2}=kd(d-2),
    \qquad
    \Gamma_2=k(d+2)(d+4),
    \qquad
    2^*=\frac{2d}{d-2},
\]
we arrive at the explicit expansion
\begin{equation}\label{eq:explicit-stability-expansion}
    \frac{\delta(u_s)}
    {\dist_H(u_s,\mathcal M)^2}
    =
    \frac{4}{d+4}
    -
    \frac{16d(d-1)}
    {3(d-2)(d+1)(d+4)(d+5)}\,s
    +O(s^2).
\end{equation}
The coefficient of $s$ is strictly negative for
every $d>2$. Hence, for all sufficiently small
$s>0$,
\[
    \frac{\delta(u_s)}
    {\dist_H(u_s,\mathcal M)^2}
    <\frac{4}{d+4}.
\]
Since
\[
    \frac{\dist_H(u_s,\mathcal M)}
    {\norm{u_s}_H}
    \longrightarrow 0
    \qquad\text{as }s\to0^+,
\]
the conclusion follows from~\eqref{eq:optimal-stability-constant} and Theorem~\ref{thm:global-stability}.
\end{proof}

\subsection{Stability for integer weight exponents}

\begin{corollary}\label{cor:integer-weight-comparison}
Suppose that $a_1,\ldots,a_M$ are nonnegative integers. Let $c_d^{\mathrm{BE}}>0$ be any constant for which the Euclidean Bianchi--Egnell inequality holds in dimension $d$. Then, for every $u\in H$,
\[
\delta(u)\ge b_d\,\dist_H(u,\M)^2,\qquad b_d=\frac{c_d^{\mathrm{BE}}}{9}.
\]
\end{corollary}

\begin{proof}
Put $m_j=a_j+1$ and let
\[
Z=(x,z_1,\ldots,z_M)
\in\R^N\times\prod_{j=1}^M\R^{m_j}=\R^d.
\]
For $u\in H$, define its block-radial lift $\widetilde{u}$ on $\R^d$ by
\[
\widetilde u(Z):=u(x,|z_1|,\ldots,|z_M|),\qquad
A_{\mathrm{lift}}:=\prod_{j=1}^M|\mathds S^{a_j}|,
\]
with $|\mathds S^0|=2$.
Let
\[
\dot H^1(\R^d)
:=
\left\{
F\in L^{2^*}(\R^d):
\nabla F\in L^2(\R^d;\R^d)
\right\},
\qquad
\norm{F}_{\dot H^1(\R^d)}
=\norm{\nabla F}_{L^2(\R^d)}.
\]
For each nonzero block $z_j \in \R^{m_j}$, write
\[
z_j=t_jw_j,\qquad t_j=|z_j|>0,\qquad w_j \in \mathds S^{m_j-1}.
\]
Then $\dd z_j = t_j^{m_j-1}\dd t_j\dd \sigma(w_j)= t_j^{a_j}\dd t_j\dd \sigma(w_j)$.
For $u\in H$, polar integration gives
\[
\begin{aligned}
    \int_{\R^d}|\widetilde {u}(Z)|^{2^*}\dd Z &=\left(\prod_{j=1}^M |\mathds S^{m_j-1}|\right) \int_{\R^N}\int_{(0,\infty)^M}|u(x,t)|^{2^*}\prod_{j=1}^M t_j^{a_j}\dd t\dd x\\    &=A_{\mathrm{lift}}\int_\Sigma|u|^{2^*}\dd\mu<\infty.    
\end{aligned}
\]
By Lemma~\ref{lem:density}, approximate $u$ by
$u_m\in\Damb$. Their lifts are Lipschitz and satisfy
the chain rule almost everywhere. Polar integration
gives convergence of the lifts in $L^{2^*}(\R^d)$
and of their gradients in $L^2(\R^d)$.
Passing to the limit in the distributional identities,
we obtain
\[
\nabla_x\widetilde u=\widetilde{\nabla_xu},
\qquad
\nabla_{z_j}\widetilde u
=\widetilde{\partial_{t_j}u}\,\frac{z_j}{|z_j|},
\]
almost everywhere. Again, polar integration yields
\begin{align}\label{eq:energy-lift}
   \int_{\R^d}|\nabla\widetilde {u} (Z)|^2\dd Z&=\left(\prod_{j=1}^M |\mathds S^{m_j-1}|\right) \int_{\R^N}\int_{(0,\infty)^M}|\nabla u(x,t)|^{2}\prod_{j=1}^M t_j^{a_j}\dd t\dd x\notag \\    &=A_{\mathrm{lift}}\int_\Sigma|\nabla u|^2\dd\mu <\infty.   
\end{align}
Thus $\widetilde u\in\dot H^1(\R^d)$.
Let $\mathcal B_d$ consist of all real scalar multiples of the Euclidean bubbles in $\R^d$, including zero. Let $S_d$ be the sharp Euclidean Sobolev constant, and set $I_d=\int_{\{Z \in \R^d \colon |Z|\le 1\}}\dd Z$.
The sharp-constant formula~\eqref{eq:normalization-ledger} gives
\[
\begin{aligned}
  \frac{S_d}{S}=\left(\frac{I_{d}}{I_w}\right)^{-1/d}&=\left( \frac{\int_{\{Z \in \R^d \colon |Z|\le 1\}} \dd Z}{\int_{\Sigma_1} \prod_{i=1}^M t_i^{a_i}\dd x\dd t}\right)^{-1/d}\\
  &=\left( \frac{\left(\prod_{j=1}^M |\mathds S^{m_j-1}|\right)\int_{\Sigma_1} \prod_{i=1}^M t_i^{a_i}\dd x\dd t}{\int_{\Sigma_1} \prod_{i=1}^M t_i^{a_i}\dd x\dd t}\right)^{-1/d}\\
  &=A_{\mathrm{lift}}^{-1/d}.  
\end{aligned}
\]
Hence,
\begin{equation}\label{eq:lift-deficit-comparison}
\widetilde{\delta}(\widetilde u):=\norm{\widetilde u}_{\dot H^1(\R^d)}^2
-S_d^{-2}\norm{\widetilde u}_{L^{2^*}(\R^d)}^2
=A_{\mathrm{lift}}\delta(u).
\end{equation}
Set
\[
\widetilde{\mathcal M}
:=\{\widetilde v:v\in\mathcal M\}.
\]
Equation~\eqref{eq:energy-lift} gives
\begin{equation}\label{eq:dist-lift}
   \dist_{\dot H^1(\R^d)}(\widetilde u, \widetilde{\mathcal M})^2=A_{\mathrm{lift}}\dist_H(u,\mathcal M)^2. 
\end{equation}
Let $z=(z_1,\ldots,z_M) \in \R^{d-N}$ and consider the reflection $R(x,z)=(x,-z)$.
For $c\neq0$,  $\lambda>0$, $y\in\R^N$ and $b\in\R^{d-N}$, let $V_0:=c\,\widetilde{v_{\lambda,y}}
\in\widetilde{\mathcal M}$ and consider the following element of $\mathcal B_d$:
\[
V(x,z)=c\,\widetilde{v_{\lambda,y}}(x,z-b)=V_0(x,z-b).
\]
We claim that
\begin{equation}\label{eq:V-1}
 \norm{V-V_0}_{\dot H^1(\R^d)}
\leq
\norm{V-V\circ R}_{\dot H^1(\R^d)}.   
\end{equation}
If $b=0$, both sides vanish. Assume henceforth that $b\ne0$. Since~\eqref{eq:V-1} is invariant under the simultaneous replacement of $V$ and $V_0$ by their negatives, we may assume that $c>0$.
The bubble Euler--Lagrange equation gives
\[
-\Delta V_0=S^{-2}|c|^{2-2^*}|V_0|^{2^*-2}V_0.
\]
The bubbles $V$, $V_0$ and $V \circ R$ have equal gradient norms. Expanding the squared distances gives
\[
\begin{aligned}
&\norm{V-V\circ R}_{\dot H^1(\R^d)}^2
-\norm{V-V_0}_{\dot H^1(\R^d)}^2\\
&\quad=
2S^{-2}|c|^{2-2^*}
\int_{\R^d}
V_0(x,z-b)^{2^*-1}
\bigl[V_0(x,z)-V_0(x,z+b)\bigr]\dd Z.
\end{aligned}
\]
The function $V_0(x,z)-V_0(x,z+b)$ is antisymmetric with respect to the hyperplane $|z|=|z+b|$, which is precisely $z\cdot b=-|b|^2/2$. The last integral becomes
\[
\begin{aligned}
\int_{\{(x,z) \in \R^N\times\R^{d-N} \colon z\cdot b>-|b|^2/2\}}
&\bigl[V_0(x,z-b)^{2^*-1}
       -V_0(x,z+2b)^{2^*-1}\bigr]\\
&\qquad{}\times
\bigl[V_0(x,z)-V_0(x,z+b)\bigr]\dd Z \ge 0,
\end{aligned}
\]
since $V_0(x,\cdot)$ is positive, radially symmetric, and decreasing as a function of $|z|$, and on this half-space $|z-b|\leq|z+2b|$ and $|z|\leq|z+b|$. This proves the claim.

Since $\widetilde u\circ R=\widetilde u$ and the $\dot H^{1}(\R^d)$ norm is invariant under reflections, we obtain
\begin{equation}\label{eq:lift-reflection-bound}
\norm{V-V\circ R}_{\dot H^1(\R^d)}
\leq
\norm{V-\widetilde u}_{\dot H^1(\R^d)}
+\norm{\widetilde{u}\circ R-V\circ R}_{\dot H^1(\R^d)}
=
2\norm{V-\widetilde u}_{\dot H^1(\R^d)}.
\end{equation}
Equations~\eqref{eq:V-1} and~\eqref{eq:lift-reflection-bound} imply
\[
\begin{aligned}
\norm{\widetilde u-V_0}_{\dot H^1(\R^d)}
&\leq
\norm{\widetilde u-V}_{\dot H^1(\R^d)}
+\norm{V-V_0}_{\dot H^1(\R^d)}\\
&\leq
3\norm{\widetilde u-V}_{\dot H^1(\R^d)},
\end{aligned}
\]
including the case $V_0=V=0$. Taking the infimum over $\mathcal B_d$ and using~\eqref{eq:dist-lift}, we obtain

\begin{equation}\label{eq:lift-distance-comparison}
A_{\mathrm{lift}}^{1/2}\dist_H(u,\mathcal M) = \dist_{\dot H^1(\R^d)}(\widetilde u,\widetilde{\mathcal M})
\leq
3\dist_{\dot H^1(\R^d)}(\widetilde u,\mathcal B_d).
\end{equation}
The Bianchi--Egnell theorem~\cite{BianchiEgnell1991}
provides $c_d^{\mathrm{BE}}>0$, depending only on $d$,
such that
\[
\widetilde{\delta}(\widetilde u)
\geq
c_d^{\mathrm{BE}}
\dist_{\dot H^1(\R^d)}(\widetilde u,\mathcal B_d)^2.
\]
Applying this to $\widetilde u$ and using
\eqref{eq:lift-deficit-comparison}
and~\eqref{eq:lift-distance-comparison}, we obtain
\[
A_{\mathrm{lift}}\delta(u)
\geq
c_d^{\mathrm{BE}}
\dist_{\dot H^1(\R^d)}(\widetilde u,\mathcal B_d)^2
\geq
\frac{c_d^{\mathrm{BE}}}{9}
A_{\mathrm{lift}}\dist_H(u,\mathcal M)^2.
\]
This proves the result with
$b_d=c_d^{\mathrm{BE}}/9$.
\end{proof}

\begin{remark}
Corollary~\ref{cor:integer-weight-comparison} gives an independent proof of stability for nonnegative integer exponents, with a constant depending only on the effective dimension $d$. The construction uses Euclidean blocks of dimensions $a_j+1$ and therefore does not extend to noninteger exponents. For those exponents, Theorem~\ref{thm:global-stability} provides a positive constant depending on the fixed parameters $N,M,a_1,\ldots,a_M$.
\end{remark}

\appendix

\section{Functional-analytic preliminaries}
\label{app:functional-framework}

\subsection{Completeness of the weighted energy space}
\label{app:completeness}

\begin{proof}[Proof of Proposition~\ref{prop:complete-new}]
First, we establish the characterization~\eqref{eq:def-H-2}:
\[
H =\left\{ u \in L^{2^*}(\mu) \colon \nabla u \in L^2(\Sigma,\mu;\R^n)\right\}.
\]
The inclusion $H\subset L^{2^*}(\mu)$ follows from inequality~\eqref{eq:w-sobolev}. Conversely, an $L^{2^*}(\mu)$ function is locally integrable in the interior of $\Sigma$, because $w$ has a positive lower bound on interior compact sets. For every $b>0$, Chebyshev's inequality gives
\[
    \mu\bigl(\{(x,t)\in\Sigma:|u(x,t)|>b\}\bigr)
    \le b^{-2^*}\int_\Sigma |u|^{2^*}\dd \mu
    <\infty.
\]
This proves~\eqref{eq:def-H-2}. 
To see that $H$ is a vector space, let $u,z\in H$ and $\lambda\in\R$. Both $u+z$ and $\lambda u$ are locally integrable in $\Sigma$, and their distributional gradients satisfy
\[
\nabla(u+z)=\nabla u+\nabla z,
\qquad
\nabla(\lambda u)=\lambda\nabla u.
\]
Thus, both gradients belong to $L^2(\Sigma,\mu;\R^n)$.
For every $b>0$, the inclusion
\[
\{|u+z|>b\}
\subset
\{|u|>b/2\}\cup\{|z|>b/2\}
\]
implies
\[
\mu(\{|u+z|>b\})
\le
\mu(\{|u|>b/2\})+\mu(\{|z|>b/2\})
<\infty.
\]
If $\lambda\ne0$, then
\[
\mu(\{|\lambda u|>b\})
=
\mu(\{|u|>b/|\lambda|\})
<\infty.
\]
If $\lambda=0$, then $0 \in H$. Therefore, $u+z,\lambda u\in H$.

Let $(u_j)$ be a Cauchy sequence in $H$. Equation~\eqref{eq:w-sobolev} gives $u_j\to u$ in $L^{2^*}(\mu)$, and $\nabla u_j\to G$ in $L^2(\mu)$. These convergences imply convergence in $L_{\mathrm{loc}}^1(\Sigma)$. For $\varphi\in\Dint$ and each coordinate $i$,
\[
 \int_\Sigma u\,\partial_i\varphi\dd x\dd t
 =\lim_j\int_\Sigma u_j\partial_i\varphi\dd x\dd t
 =-\lim_j\int_\Sigma\partial_i u_j\varphi\dd x\dd t
 =-\int_\Sigma G_i\varphi\dd x\dd t.
\]
Hence $\nabla u=G$ and $u\in H$. 

If $\nabla(u-z)=0$, then $u-z$ is constant on the connected domain $\Sigma$. A nonzero constant cannot be in $L^{2^*}(\mu)$ since $\mu(\Sigma)=\infty$. Thus $u=z$ almost everywhere, and the energy norm is definite.
\end{proof}

\subsection{Smooth approximation in the energy space}
\label{app:density}

\begin{proof}[Proof of Lemma~\ref{lem:density}]
Let $u \in H$ and choose a cutoff function $\chi_R \in C^{\infty}_c(\R^{n})$, with
\[
0\le\chi_R\le1,\qquad \chi_R\equiv1 \text{ on } B_R,\qquad \chi_R\equiv0 \text{ on } \R^{n} \setminus B_{2R},\qquad |\nabla\chi_R|\le C/R.
\]
Put $u_R=\chi_Ru$. We have $u_R \to u$ pointwise, $|u_R|\le |u|$, and $|\nabla u_R| = |\nabla \chi_R u+\chi_R \nabla u|\le |u\nabla\chi_R|+|\nabla u|$. H\"older's inequality gives
\begin{align*}
 \int_\Sigma |u\nabla\chi_R|^2\dd\mu
 &\le \frac C{R^2}\left(\int_{A_R}|u|^{2^*}\dd\mu\right)^{2/2^*}
       \mu(A_R)^{1-2/2^*}\\
 &\le C\left(\int_{\Sigma\setminus B_R}|u|^{2^*}\dd\mu\right)^{2/2^*}\longrightarrow0,
\end{align*}
where $A_R=\Sigma\cap(B_{2R}\setminus B_R)$. Dominated convergence yields
\[
u_R \to u\qquad \text{in both } H\text{ and }L^{2^*}(\mu).
\]
For $\varepsilon>0$, $1\le p<\infty$ and $F \in L^{p}(\mu)$,  define the translation $(\tau_{\varepsilon} F)(x,t)=F(x,t+\varepsilon\mathbf1)$, where $\mathbf1=(1,\ldots,1) \in \R^{M}$. 
Since $a_j\ge0$, a change of variables gives
\[
\norm{\tau_\varepsilon F}_{L^p(\mu)}^p
=
\int_{\R^N\times(\varepsilon,\infty)^M}
|F(x,s)|^p
\prod_{j=1}^M(s_j-\varepsilon)^{a_j}\dd x\dd s
\le \norm F_{L^p(\mu)}^p.
\]
For $F\in C_c^\infty(\Sigma)$, dominated convergence
gives $\tau_\varepsilon F\to F$ in $L^p(\mu)$.
Density and the contraction estimate extend this
convergence to every $F\in L^p(\mu)$. Hence,
\[
 \norm{\tau_{\varepsilon} u_R-u_R}_{L^{2^*}(\mu)}+
 \norm{\nabla \tau_{\varepsilon} u_R-\nabla u_R}_{L^2(\mu)}\to0,
\]
because $\nabla \tau_{\varepsilon} u_R=\tau_{\varepsilon}\nabla u_R$.

Fix $R,\varepsilon > 0$ and define the set $V_{\varepsilon} :=\R^N \times (-\varepsilon/2,\infty)^M$. Since
\[
\prod_{j=1}^M(t_j+\varepsilon)^{a_j}
\ge(\varepsilon/2)^{\sum_{j=1}^M a_j}
\qquad\text{on }V_\varepsilon,
\]
a change of variables gives
$\tau_\varepsilon u_R\in L^{2^*}(V_\varepsilon)$
and $\nabla(\tau_\varepsilon u_R)\in L^2(V_\varepsilon)$,
with respect to Lebesgue measure.
Choose $\eta\in C_c^\infty(V_\varepsilon)$ equal to one on a neighborhood of the support of $\tau_{\varepsilon}u_R$ in $\overline\Sigma$. The function $F=\eta \tau_{\varepsilon} u_R$, extended by zero, belongs to $L^{2^*}(\R^{n})$, with distributional gradient in $L^2(\R^{n})$ and agrees with $\tau_{\varepsilon} u_R$ on $\Sigma$. 

For a standard mollifier $\rho_\delta$,
\[
F*\rho_\delta\to F \text{ in } L^{2^*}(\R^{n}),\qquad \nabla (F*\rho_\delta)\to \nabla F \text{ in } L^{2}(\R^{n})
\]
as $\delta\to0^+$. For sufficiently small $\delta$, $F$ and its mollifications are supported in a common bounded set. Since $w$ is bounded above on bounded subsets of $\Sigma$, the convergence also holds in the
corresponding weighted norms after restriction to
$\Sigma$.

Finally, for each integer $j\ge1$, choose $R_j$ such that 
\begin{equation}\label{eq:part-1}
     \norm{u_{R_j}-u}_{L^{2^*}(\mu)}+
     \norm{\nabla u_{R_j}-\nabla u}_{L^2(\mu)} < 1/(3j).
\end{equation}
 For this choice of $R_j$, choose $\varepsilon_j \in (0,1/j)$ such that
\begin{equation}\label{eq:part-2}
     \norm{\tau_{\varepsilon_j} u_{R_j}-u_{R_j}}_{L^{2^*}(\mu)}+
     \norm{\nabla \tau_{\varepsilon_j} u_{R_j}-\nabla u_{R_j}}_{L^2(\mu)} < 1/(3j).
\end{equation}
Choose $\eta\in C_c^\infty(V_{\varepsilon_j})$ equal to one on a neighborhood of the support of $\tau_{\varepsilon_{j}}u_{R_j}$ in $\overline\Sigma$. Extend the function $F_j=\eta \tau_{\varepsilon_j} u_{R_j}$ by zero; its restriction to $\Sigma$ equals $\tau_{\varepsilon_j} u_{R_j}$. Choose $0<\delta_j<1/j$ so that
 \begin{equation}\label{eq:part-3}
     \norm{F_j*\rho_{\delta_j} -F_j}_{L^{2^*}(\mu)}+
     \norm{\nabla (F_j*\rho_{\delta_j}) -\nabla F_j}_{L^2(\mu)} < 1/(3j).
\end{equation}
By equations~\eqref{eq:part-1},~\eqref{eq:part-2}, and~\eqref{eq:part-3}, writing  $u_j=(F_j*\rho_{\delta_j})|_\Sigma$, 
\[
\norm{u_j-u}_{L^{2^*}(\mu)} + \norm{\nabla u_j- \nabla u}_{L^{2}(\mu)} < 1/j.
\]
\end{proof}

\subsection{Compactness of the fixed-bubble embedding}
\label{app:compactness}

\begin{proof}[Proof of Proposition~\ref{cor:compact-embed}]
Write $v=v_{\lambda,y}$ for the fixed positive normalized bubble.
For every $h\in H$,
H\"older's inequality gives
\begin{align*}
\int_{\Sigma} |h|^2v^{2^*-2}\dd \mu
&\le
\left(\int_{\Sigma} |h|^{2^*}\dd \mu\right)^{2/2^*}
\left(\int_{\Sigma} v^{2^*}\dd \mu\right)^{(2^*-2)/2^*}\\
&\le
S^2\norm h_H^2
\left(\int_{\Sigma} v^{2^*}\dd \mu\right)^{2/d}\\
&\le S^2\norm h_H^2.
\end{align*}
Thus the inclusion $H\hookrightarrow K_v$ is continuous. Let $(h_j)$ be a bounded sequence in $H$, and choose $C_H>0$ such that
\[
\sup_j\norm{h_j}_H\le C_H.
\]
We first establish compactness locally in the interior of $\Sigma$. Fix an open ball $B$ whose closure is contained in $\Sigma$. Then
\[
c_B:=\min_{(x,t)\in\overline B}w(x,t)
\]
is strictly positive. Consequently,
\[
\int_B|\nabla h_j|^2\dd x \dd t
\le
c_B^{-1}\int_B|\nabla h_j|^2\dd \mu
\le
c_B^{-1}C_H^2.
\]
H\"older's inequality and the weighted Sobolev inequality
give
\begin{align*}
\int_B|h_j|^2\dd x \dd t
&\le
|B|^{1-2/2^*}
\left(\int_B|h_j|^{2^*}\dd x \dd t\right)^{2/2^*}\\
&\le
|B|^{1-2/2^*}c_B^{-2/2^*}
\norm{h_j}_{L^{2^*}(\mu)}^2\\
&\le
|B|^{1-2/2^*}c_B^{-2/2^*}S^2C_{H}^2.
\end{align*}
Hence $(h_j)$ is bounded in the space $W^{1,2}(B)$.
The local $W^{1,2}$ interpretation of elements of $H$ follows from the distributional definition and the preceding local bounds.
The Rellich compactness theorem therefore yields a subsequence converging in $L^2(B,\dd x\dd t)$.
Choose increasing compact sets $K_m\subset \subset\Sigma$ such that
\[
\bigcup_{m=1}^{\infty}K_m=\Sigma.
\]
Cover each $K_m$ by finitely many balls whose closures lie in $\Sigma$. Successive applications of Rellich compactness, followed by a diagonal extraction, give a single subsequence, still denoted by $(h_j)$, which is Cauchy in $L^2(K_m,\dd x\dd t)$ for every fixed $m$. Note that
\[
c_m:=\int_{\Sigma\setminus K_m}v^{2^*}\dd \mu
\longrightarrow 0.
\]
Applying the estimate used to establish continuity to $h_j-h_k$ on $E=\Sigma\setminus K_m$, we obtain
\begin{equation*}
    \int_{\Sigma\setminus K_m}
|h_j-h_k|^2v^{2^*-2}\dd \mu
\le S^2\norm{h_j-h_k}_H^2 c_m^{2/d}\le 4S^2C_H^2c_m^{2/d} \longrightarrow 0, \text{ as } m\to\infty,
\end{equation*}
uniformly in $j$ and $k$. On the other hand, for each fixed $m$, the density $v^{2^*-2}w$ is bounded above on $K_m$. Writing $C_m:=\sup_{K_m}v^{2^*-2}w$, we have
\[
\int_{K_m}|h_j-h_k|^2v^{2^*-2}\dd \mu
\le
C_m\int_{K_m}|h_j-h_k|^2\dd x\dd t
\longrightarrow 0
\]
as $j,k\to\infty$. Therefore, $(h_j)$ is a Cauchy sequence in $K_v$ and hence converges in $K_v$. It remains to prove that the inclusion has dense range. Since $\Dint\subset H$, it suffices to show that $\Dint$ is dense in $K_v$. 

Let $f\in K_v$, and define $f_m:=f\,\mathbf1_{K_m}$.
By dominated convergence,
\[
\norm{f-f_m}_{K_v}^2
=
\int_{\Sigma\setminus K_m}|f|^2v^{2^*-2}\dd \mu
\longrightarrow 0.
\]
Fix $m$ and choose a bounded open set $U_m$ satisfying
\[
K_m\subset U_m,
\qquad
\overline{U}_m\subset\Sigma.
\]
The density $\rho:=v^{2^*-2}w$ is bounded above and bounded away from zero on $\overline{U}_m$. Thus there exist constants $0<c_m'\le C_m'<\infty$ such that
\[
c_m'\le \rho(x,t)\le C_m'
\qquad\text{for every }(x,t)\in U_m.
\]
In particular, $f_m\in L^2(U_m, \dd x\dd t)$.
By the standard density of $C_c^\infty(U_m)$ in
$L^2(U_m,\dd x \dd t)$, there exist
$\varphi_{m,\ell}\in C_c^\infty(U_m)$ such that
\[
\norm{\varphi_{m,\ell}-f_m}_{L^2(U_m,\dd x\dd t)}
\longrightarrow 0
\qquad\text{as }\ell\to\infty.
\]
Extending these functions by zero outside $U_m$, we have
$\varphi_{m,\ell}\in C_c^\infty(\Sigma)$ and
\[
\norm{\varphi_{m,\ell}-f_m}_{K_v}^2
\le
C_m'\norm{\varphi_{m,\ell}-f_m}_{L^2(U_m,\dd x\dd t)}^2
\longrightarrow 0.
\]
Choose $\ell(m)$ so that
\[
\norm{\varphi_{m,\ell(m)}-f_m}_{K_v}<\frac1m.
\]
Then
\[
\norm{\varphi_{m,\ell(m)}-f}_{K_v}
\le
\frac1m+\norm{f_m-f}_{K_v}
\longrightarrow 0.
\]
Therefore $\Dint=C_c^\infty(\Sigma)$ is dense in $K_v$.
\end{proof}

\subsection{Self-adjointness and compact inverse of the linearized operator}
\label{app:form-operator}

\begin{proof}[Proof of Proposition~\ref{prop:compact-L}]
We use the previously established facts that $H$ is a Hilbert space, that the inclusion $H\hookrightarrow K_v$ is compact and has dense range, and that
\[
\norm h_{K_v}\le S\norm h_H
\qquad\text{for every }h\in H.
\]
Fix $f\in K_v$. For every $h \in H$,
\[
|(f,h)_{K_v}|
\le \norm{f}_{K_v}\norm h_{K_v}
\le S\norm{f}_{K_v}\norm h_H.
\]
The map $h\mapsto(f,h)_{K_v}$ is a bounded linear functional on $H$. The Riesz representation theorem gives a unique
$u\in H$ such that
\[
\langle u,h\rangle_H=(f,h)_{K_v},\qquad h \in H.
\]
By the definition of $\mathcal L_v$, this means that
$u\in D(\mathcal L_v)$ and $\mathcal L_vu=f$.
Conversely, any solution of $\mathcal L_vu=f$ satisfies the weak identity~\eqref{eq:def-weakform}. Define $Tf:=u$. Then $T$ is linear, $\mathcal L_vT f=f$ for every $f \in K_v$ and $T\mathcal L_vu=u$ for every $u \in D(\mathcal L_v)$.
Consequently, $T=\mathcal L_v^{-1}$ and the range $\operatorname{Ran}(T) =D(\mathcal L_v)$. Taking $h=u$ in the weak identity~\eqref{eq:def-weakform} gives
\[
\norm u_H^2
=(f,u)_{K_v}
\le S\norm{f}_{K_v}\norm u_H.
\]
Consequently, $\norm{Tf}_H\le S\norm{f}_{K_v}$ and $\norm{Tf}_{K_v}\le S^2\norm{f}_{K_v}$. In particular, $T$ is bounded.

For a bounded sequence $(f_n)$ in $K_v$,  $(Tf_n)$ is bounded in $H$. Compactness of $H\hookrightarrow K_v$
then yields a subsequence converging in $K_v$, so $T:K_v\to K_v$ is compact.

For $f,g\in K_v$, the weak identities for $Tf$ and $Tg$ imply that $T$ is self-adjoint because
\[
(Tf,g)_{K_v}
=\langle Tf,Tg \rangle_H
=(f,Tg)_{K_v}.
\]
It is also injective, because $\mathcal L_vTf=f$. Therefore, $\operatorname{Ran}(T)^\perp
=\ker T^*
=\ker T
=\{0\}$.
It follows that
\[
\overline{D(\mathcal L_v)}^{\,K_v}
=
\overline{\operatorname{Ran}(T)}^{\,K_v}
=K_v.
\]
For $u,z\in D(\mathcal L_v)$, the defining weak identity gives $ (\mathcal L_vu,z)_{K_v}=\langle u,z\rangle_H=(u,\mathcal L_vz)_{K_v}$. Hence $\mathcal L_v$ is symmetric. Take $y\in D(\mathcal L_v^*)$ and set $g:=\mathcal L_v^*y$. By the definition of the adjoint,
\[
(\mathcal L_vu,y)_{K_v}=(u,g)_{K_v}
\qquad\text{for every }u\in D(\mathcal L_v).
\]
Substituting $u=Tf$, with arbitrary $f\in K_v$, and using the self-adjointness of $T$, we obtain
\[
(f,y)_{K_v}
=(Tf,g)_{K_v}
=(f,Tg)_{K_v}.
\]
Therefore, $y=Tg\in D(\mathcal L_v)$ and $\mathcal L_vy=g$. This proves that $\mathcal L_v^*\subset\mathcal L_v$. The reverse inclusion follows from symmetry. For $u\in D(\mathcal L_v)$, taking $h=u$ in the defining identity and using the continuous embedding yields
\[
(\mathcal L_vu,u)_{K_v}
=\norm u_H^2
\ge S^{-2}\norm u_{K_v}^2.
\]
Finally, the inverse $T$ is positive, since its weak identity gives
\[
(Tf,f)_{K_v}=\norm{Tf}_H^2\ge0
\qquad(f\in K_v).
\]
By the spectral theorem for compact self-adjoint operators, there exists an orthonormal basis $(e_j)$ of $K_v$ such that
\[
Te_j=\tau_j e_j,
\qquad
\tau_j>0,
\qquad
\tau_j\longrightarrow0.
\]
Set $\gamma_j:=\tau_j^{-1}$. Since
$e_j=T(\tau_j^{-1}e_j)$, we have
\[
e_j\in D(\mathcal L_v),
\qquad
\mathcal L_ve_j=\gamma_j e_j.
\]
The defining weak identity gives
\[
\langle e_j,h\rangle_H=\gamma_j(e_j,h)_{K_v}
\qquad\text{for every }h\in H.
\]
The system $(e_j/\sqrt{\gamma_j})$ is orthonormal in $H$. If $h\in H$ is orthogonal to every $e_j$ in $H$, the weak identity gives $(h,e_j)_{K_v}=0$ for every $j$. Since $(e_j)$ is a basis of $K_v$ and the inclusion $H\hookrightarrow K_v$ is injective, $h=0$. Thus $(e_j/\sqrt{\gamma_j})$ is an orthonormal basis of $H$. For $h \in H$, we may write 
\[
h =\sum _{j} c_j \frac{e_j}{\sqrt{\gamma_j}},
\]
where $c_j = \sqrt{\gamma_j} (h,e_j)_{K_v}$. Thus,
\[
\norm h_H^2
=\sum_j\gamma_j |(h,e_j)_{K_v}|^2.
\]
Conversely, let $h\in K_v$ satisfy
\[
\sum_j\gamma_j |(h,e_j)_{K_v}|^2<\infty.
\]
The partial sums $h_L=\sum_{j=1}^{L} (h,e_j)_{K_v} e_j$ are Cauchy in $H$. Hence $h_L \to \widetilde h$ in $H$. The continuous embedding yields convergence in $K_v$. Since $h_L\to h$ in $K_v$, uniqueness of the limit gives  $h=\widetilde h\in H$. Consequently,
\[
H=
\Big\{
h\in K_v:
\sum_j\gamma_j |(h,e_j)_{K_v}|^2<\infty
\Big\}.
\]
By the spectral definition of the positive square root,
\[
\mathcal L_v^{1/2}h
=\sum_j\sqrt{\gamma_j}\,(h,e_j)_{K_v}e_j,
\]
with domain precisely the set for which this series converges
in $K_v$. Hence
\[
D(\mathcal L_v^{1/2})=H,
\qquad
\norm{\mathcal L_v^{1/2}h}_{K_v}^2
=\sum_j\gamma_j |(h,e_j)_{K_v}|^2
=\norm h_H^2.
\]
\end{proof}

\section*{Declarations}

\noindent\textbf{Funding.}
J. M. do \'O acknowledges partial financial support from
the National Council for Scientific and Technological Development
(CNPq), under grants 312435/2026-6, 409764/2023-0,
and 443594/2023-6; CAPES, through the MATH-AmSud program
(grant 88887.878894/2023-00); and the Para\'iba State Research
Foundation (FAPESQ), under grant 3034/2021.

\medskip

\noindent\textbf{Authors' contributions.}
All authors contributed to the mathematical results, verified
the proofs, and participated in the writing and revision of
the manuscript. All authors read and approved the final version.

\medskip

\noindent\textbf{Data availability.}
No datasets were generated or analyzed during this study.

\medskip

\noindent\textbf{Ethics approval.}
Not applicable.

\medskip

\noindent\textbf{Conflict of interest.}
The authors declare that they have no conflicts of interest.

\medskip

\noindent\textbf{Declaration of AI-assisted editing.}
The authors used ChatGPT (OpenAI) to assist with language editing, including improvements to grammar, clarity, and readability. All suggested changes were reviewed by the authors, who retain full responsibility for the scientific content of the manuscript.


\bibliographystyle{abbrv}
\bibliography{bibliography}

@article{Nazaret,
 author = {Nazaret, Bruno},
 title = {Best constant in {Sobolev} trace inequalities on the half-space},
 journal = {Nonlinear Anal.},
 volume = {65},
 number = {10},
 pages = {1977--1985},
 year = {2006},
 doi = {10.1016/j.na.2005.05.069}
}

@article{Cordero,
 author = {Cordero-Erausquin, D. and Nazaret, B. and Villani, C.},
 title = {A mass-transportation approach to sharp {Sobolev} and {Gagliardo}-{Nirenberg} inequalities},
 journal = {Advances in Mathematics},
 volume = {182},
 number = {2},
 pages = {307--332},
 year = {2004},
 doi = {10.1016/S0001-8708(03)00080-X}
}

@article{Figalli,
 author = {Figalli, A. and Maggi, F. and Pratelli, A.},
 title = {A mass transportation approach to quantitative isoperimetric inequalities},
 journal = {Invent. Math.},
 volume = {182},
 number = {1},
 pages = {167--211},
 year = {2010},
 doi = {10.1007/s00222-010-0261-z}
}

@article{Nguyen2015,
 author = {Nguyen, Van Hoang},
 title = {Sharp weighted {Sobolev} and {Gagliardo}-{Nirenberg} inequalities on half-spaces via mass transport and consequences},
 fjournal = {Proceedings of the London Mathematical Society. Third Series},
journal = {Proceedings of the London Mathematical Society},
 issn = {0024-6115},
 volume = {111},
 number = {1},
 pages = {127--148},
 year = {2015},
 language = {English},
 doi = {10.1112/plms/pdv026},
 zbMATH = {6464909},
 Zbl = {1331.26043}
}

@article{BianchiEgnell1991,
  author  = {Bianchi, Gabriele and Egnell, Henrik},
  title   = {A Note on the {Sobolev} Inequality},
  journal = {Journal of Functional Analysis},
  volume  = {100},
  year    = {1991},
  pages   = {18--24}
}

@article{CabreRosOton2013,
  author  = {Cabr{\'e}, Xavier and Ros-Oton, Xavier},
  title   = {Sobolev and Isoperimetric Inequalities
             with Monomial Weights},
  journal = {Journal of Differential Equations},
  volume  = {255},
  year    = {2013},
  pages   = {4312--4336},
  doi     = {10.1016/j.jde.2013.08.010}
}

@article{Seuffert2017,
  author  = {Seuffert, Francis},
  title   = {An Extension of the {Bianchi--Egnell}
             Stability Estimate to {Bakry}, {Gentil},
             and {Ledoux}'s Generalization of the
             {Sobolev} Inequality to Continuous Dimensions},
  journal = {Journal of Functional Analysis},
  volume  = {273},
  year    = {2017},
  pages   = {3094--3149},
  doi     = {10.1016/j.jfa.2017.07.001}
}

@article{SeuffertCorrigendum2021,
  author  = {Seuffert, Francis},
  title   = {Corrigendum to ``{An} extension of the
             {Bianchi--Egnell} stability estimate
             to {Bakry}, {Gentil}, and {Ledoux}'s
             generalization of the {Sobolev}
             inequality to continuous dimensions''},
  journal = {Journal of Functional Analysis},
  volume  = {281},
  year    = {2021},
  pages   = {109073},
  doi     = {10.1016/j.jfa.2021.109073}
}

@article{CiraoloPacellaPolvara2025,
  author  = {Ciraolo, Giulio and Pacella, Filomena
             and Polvara, Camilla Chiara},
  title   = {Stability for the {Sobolev} Inequality
             in Cones},
  journal = {Journal of Differential Equations},
  volume  = {433},
  year    = {2025},
  pages   = {113325},
  doi     = {10.1016/j.jde.2025.113325}
}

@article{DouLiu2026,
  author  = {Dou, Jingbo and Liu, Gemei},
  title   = {Sharp Stability of the Weighted {Sobolev}
             Inequality Involving Divergent Operators
             on the Half Space},
  journal = {Journal of the London Mathematical Society},
  volume  = {113},
  year    = {2026},
  pages   = {e70557},
  doi     = {10.1112/jlms.70557}
}

@article{Konig2023,
  author  = {K{\"o}nig, Tobias},
  title   = {On the Sharp Constant in the
             {Bianchi--Egnell} Stability Inequality},
  journal = {Bulletin of the London Mathematical Society},
  volume  = {55},
  year    = {2023},
  pages   = {2070--2075},
  doi     = {10.1112/blms.12837}
}

@article{Konig2025,
  author  = {K{\"o}nig, Tobias},
  title   = {Stability for the {Sobolev} inequality:
             Existence of a minimizer},
  journal = {Journal of the European Mathematical Society},
  year    = {2025},
  note    = {Published online first},
  doi     = {10.4171/JEMS/1582},
  url     = {https://doi.org/10.4171/JEMS/1582}
}

@misc{LamLuRussanov2026,
  author       = {Lam, Nguyen and Lu, Guozhen
                  and Russanov, Andrey},
  title        = {The stability of sharp {Poincar{\'e}}
                  and {Brascamp--Lieb} inequalities
                  with full monomial weights},
  year         = {2026},
  month        = oct,
  howpublished = {arXiv preprint arXiv:2610.10337},
  url          = {https://arxiv.org/abs/2610.10337}
}

@article{CastroCornejo2023,
  author  = {Castro, Hern{\'a}n and Cornejo, Marco},
  title   = {{Poincar\'e}'s inequality and {Sobolev} spaces with monomial weights},
  journal = {Mathematische Nachrichten},
  volume  = {296},
  number  = {10},
  pages   = {4500--4522},
  year    = {2023},
  doi     = {10.1002/mana.202200100}
}

@article{BrezisLieb1983,
  author  = {Brezis, Ha{\"i}m and Lieb, Elliott H.},
  title   = {A relation between pointwise convergence of functions and convergence of functionals},
  journal = {Proceedings of the American Mathematical Society},
  volume  = {88},
  number  = {3},
  pages   = {486--490},
  year    = {1983},
  doi     = {10.1090/S0002-9939-1983-0699419-3}
}

@article{GurkaLangMihula2025,
  author  = {Gurka, Petr and Lang, Jan and Mihula, Zden{\v e}k},
  title   = {Quantitative analysis of optimal {Sobolev--Lorentz} embeddings with {$\alpha$}-homogeneous weights},
  journal = {The Journal of Geometric Analysis},
  volume  = {35},
  year    = {2025},
  note    = {Article 146},
  doi     = {10.1007/s12220-025-01946-0}
}

@article{FigalliZhang2022,
  author  = {Figalli, Alessio and Zhang, Yi Ru-Ya},
  title   = {Sharp gradient stability for the {Sobolev} inequality},
  journal = {Duke Mathematical Journal},
  volume  = {171},
  number  = {12},
  pages   = {2407--2459},
  year    = {2022},
  doi     = {10.1215/00127094-2022-0051}
}

@article{Lions1985LimitI,
  author  = {Lions, Pierre-Louis},
  title   = {The concentration-compactness principle in the calculus of variations. {The} limit case, part 1},
  journal = {Revista Matem{\'a}tica Iberoamericana},
  volume  = {1},
  number  = {1},
  pages   = {145--201},
  year    = {1985},
  doi     = {10.4171/RMI/6}
}

@article{CintiGlaudoPratelliRosOtonSerra2022,
  author  = {Cinti, Eleonora and Glaudo, Federico
             and Pratelli, Aldo and Ros-Oton, Xavier
             and Serra, Joaquim},
  title   = {Sharp quantitative stability for
             isoperimetric inequalities with
             homogeneous weights},
  journal = {Transactions of the American
             Mathematical Society},
  volume  = {375},
  number  = {3},
  pages   = {1509--1550},
  year    = {2022},
  doi     = {10.1090/tran/8525}
}

@article{DolbeaultEstebanFigalliFrankLoss2025,
  author  = {Dolbeault, Jean and Esteban, Maria J.
             and Figalli, Alessio and Frank, Rupert L.
             and Loss, Michael},
  title   = {Sharp stability for {Sobolev} and
             log-{Sobolev} inequalities,
             with optimal dimensional dependence},
  journal = {Cambridge Journal of Mathematics},
  volume  = {13},
  number  = {2},
  pages   = {359--430},
  year    = {2025},
  doi     = {10.4310/CJM.250325022725}
}

@book{DunklXu2014,
  author    = {Dunkl, Charles F. and Xu, Yuan},
  title     = {Orthogonal Polynomials of Several Variables},
  edition   = {Second},
  series    = {Encyclopedia of Mathematics and its Applications},
  volume    = {155},
  publisher = {Cambridge University Press},
  address   = {Cambridge},
  year      = {2014},
  isbn      = {978-1-107-07189-6},
  doi       = {10.1017/CBO9781107786134}
}

\end{document}